\documentclass[11pt]{amsart}
\usepackage{amsmath,amssymb,amsthm}
\usepackage[margin=1.05in]{geometry}
\usepackage{microtype}
\usepackage{enumitem}

\theoremstyle{plain}
\newtheorem{theorem}{Theorem}[section]
\newtheorem{lemma}[theorem]{Lemma}
\newtheorem{proposition}[theorem]{Proposition}
\newtheorem{corollary}[theorem]{Corollary}
\theoremstyle{definition}
\newtheorem{definition}[theorem]{Definition}
\newtheorem{example}[theorem]{Example}
\theoremstyle{remark}
\newtheorem{remark}[theorem]{Remark}
\newtheorem{question}[theorem]{Question}

\usepackage{hyperref}
\hypersetup{colorlinks=true, linkcolor=blue, citecolor=blue,
  urlcolor=blue}

\newcommand{\TP}{\mathbb{TP}}
\newcommand{\TT}{\mathbb{T}}

\newcommand{\PP}{\mathbb{P}}
\newcommand{\CC}{\mathbb{C}}
\newcommand{\RR}{\mathbb{R}}
\newcommand{\ZZ}{\mathbb{Z}}
\newcommand{\QQ}{\mathbb{Q}}
\newcommand{\NN}{\mathbb{N}}
\newcommand{\deff}{\delta}
\newcommand{\spread}{\operatorname{spread}}
\newcommand{\spn}{\operatorname{span}}
\newcommand{\New}{\operatorname{New}}
\newcommand{\Th}{\Theta}
\newcommand{\Si}{\Sigma}
\newcommand{\rank}{\operatorname{rank}}
\newcommand{\supp}{\operatorname{supp}}

\title[Griffiths defect relation for tropical and exponential-sum-type maps]{Griffiths' defect relation\\ for tropical and exponential-sum-type maps\\ of any source dimension}

\author{Tingbin Cao}
\address{Department of Mathematics, Nanchang University, Nanchang, Jiangxi 330031, P. R. China}
\email{tbcao@ncu.edu.cn}


\begin{document}

\begin{abstract}
Griffiths' conjecture asks whether the Carlson--Griffiths defect bound
$\sum_j\deff_f(D_j)\le(n+1)/d$, proved for equidimensional maps and smooth hypersurfaces in normal
crossings, survives for sources of smaller dimension than the target. We establish the bound in two
categories where the defect of a single hypersurface is exact. In the tropical category we identify
the combinatorial counterparts of the two geometric hypotheses: regularity of the tropical
hypersurface plays the role of smoothness, and combinatorial normal position --- capacity, a Hall
condition on tangent data at the coordinate points --- that of normal crossings; this dictionary is
sharp and the bound is attained. The relation then holds for every tropical map $\RR^s\to\TP^n$ of
any source dimension: the defect is a ratio of mean values of support functions, and $(n+1)/d$ is
produced by a Hall matching and a gap identity rather than a curvature estimate, with no ramification
term. The same mechanism settles Griffiths' conjecture for maps whose components are finite
exponential sums with complex exponents whose vectors
$(\operatorname{Re}\lambda,\operatorname{Im}\lambda)$ are nonzero and $\QQ$-linearly independent
in $\RR^{2m}$, with no cancellation of leading exponents, irrespective of the source and target
dimensions, with an $O(1)$ error.
\end{abstract}

\maketitle

\section{Introduction}\label{sec:intro}

We prove the defect bound $\sum_j\deff_f(D_j)\le(n+1)/d$ of Carlson and Griffiths in two
categories in which the defect of a single hypersurface can be computed exactly: tropical maps, and
maps whose components are finite exponential sums with complex exponents. In both the constant is produced
by one combinatorial certificate rather than by a curvature integral. In the tropical category the
bound holds for \emph{every} source, of any dimension and with arbitrary Newton polytopes
(\S\ref{sec:anyk}); in the classical one it holds for every exponential-sum map, with no restriction
on the Newton polytopes (\S\ref{sec:exp}). The two theorems are two incarnations of one combinatorial
mechanism (\S\ref{ss:dictionary}).

\subsection{Griffiths' conjecture}\label{ss:classical}

Let $f\colon\CC^m\to\PP^n(\CC)$ be a holomorphic map with reduced representation
$\mathbf f=(f_0,\dots,f_n)$, and let $D$ be a hypersurface of degree $d$ defined by a form $Q$. With
$\omega_{2m}:=\sigma(S^{2m-1})=\frac{2\pi^m}{(m-1)!}$ the area of the unit sphere
$S^{2m-1}\subset\CC^m\simeq\RR^{2m}$ (the case $s=2m$ of
$\omega_s=\sigma(S^{s-1})=\frac{2\pi^{s/2}}{\Gamma(s/2)}$ in \S\ref{ss:prelimnevan}, cf.\ \cite{caopeng}) and
\[
T_f(r)=\frac{1}{\omega_{2m}}\int_{S^{2m-1}}\log\|\mathbf f(r\theta)\|\,d\sigma(\theta),
\]
the proximity function and the counting function of $f$ with respect to $D$ being
\[
m_f(r,D)=\frac{1}{\omega_{2m}}\int_{S^{2m-1}}\log\frac{\|\mathbf f(r\theta)\|^d\|Q\|}{|Q\circ f(r\theta)|}\,d\sigma(\theta),
\qquad
N_f(r,D)=N_f\bigl(r,(Q\circ f)_0\bigr),
\]
where $\|Q\|$ is the maximum of the absolute values of the coefficients of $Q$, and
$N_f(r,(Q\circ f)_0)$ is the integrated counting function of the zeros of $Q\circ f$, with
multiplicities; by Jensen's formula
$N_f(r,D)=\frac{1}{\omega_{2m}}\int_{S^{2m-1}}\log|Q\circ f(r\theta)|\,d\sigma(\theta)+O(1)$.
The first main theorem $m_f(r,D)+N_f(r,D)=d\,T_f(r)+O(1)$ holds, and the
\emph{defect} is $\deff_f(D)=1-\limsup_{r\to\infty}N_f(r,D)/(d\,T_f(r))\in[0,1]$. For hyperplanes in
general position and a linearly nondegenerate curve, Cartan \cite{Cartan} proved
\begin{equation}\label{eq:cartan}
(q-n-1)T_f(r)\ \le\ \sum_{j=1}^{q}N_f(r,H_j)-N_W(r,0)+O\bigl(\log^+(rT_f(r))\bigr),
\end{equation}
where $W=W(f_0,\dots,f_n)$ is the Wronskian and $N_W(r,0)$ is the integrated counting function of its
zeros with multiplicities, whence $\sum_j\deff_f(H_j)\le n+1$. Replacing hyperplanes by hypersurfaces can be done in two ways,
and the two give different constants: for an algebraically nondegenerate curve and hypersurfaces in
general position the constant is still $n+1$ --- this is Shiffman's conjecture \cite{Shiffman79},
proved by Ru \cite{Ru04,Ru09} and, for slowly moving hypersurfaces, by Dethloff and Tan
\cite{DethloffTan11} --- while without algebraic nondegeneracy the bound $2n$ is known
\cite{Shiffman79,ES}; with smoothness and normal crossings, by contrast, the constant is divided by the
degree.

The second alternative is Carlson--Griffiths \cite{CG}: for a nondegenerate
$f\colon\CC^n\to\PP^n(\CC)$ (its Jacobian not identically zero) --- source and target of the same dimension --- and smooth hypersurfaces
$D_1,\dots,D_q$ of a common degree $d$ with $D_1+\cdots+D_q$ of normal crossings,
\begin{equation}\label{eq:classical}
\sum_{j=1}^{q}\deff_f(D_j)\ \le\ \frac{n+1}{d},
\end{equation}
the constant being the ratio of Chern classes
$c_1(K_{\PP^n}^{\vee})/c_1(\mathcal O_{\PP^n}(d))=(n+1)/d$.
Their theorem is proved under the hypothesis $q>(n+1)/d$ \cite[(0.2)]{CG}, which is exactly the range
in which \eqref{eq:classical} is not implied by $\deff\le1$; for $q\le(n+1)/d$ the inequality is
trivial. The several-variable theory on which such statements rest is developed in \cite{GK73}, where
the source is allowed to have dimension $m$ larger than that of the target; combined with
\eqref{eq:classical}, which is the equidimensional case $m=n$, this covers every $m\ge n$ (see also
\cite{Griffiths76,NW14}, the second for a systematic account including the Diophantine side).
Equivalently \eqref{eq:classical} reads $\sum_jm_f(r,D_j)\le(n+1)T_f(r)+o(T_f(r))$, which is Cartan's
constant $n+1$; the degree enters when the proximity function is converted into defects, where it yields
$(n+1)/d$. Since $(n+1)/d\le n+1$, it is stronger than the
general-position bound by the factor $d$. The case not covered by \cite{CG,GK73} is therefore $m<n$: in \cite{Griffiths} Griffiths asked
whether \eqref{eq:classical} survives when the source is of dimension $m<n$, smoothness and normal
crossings being kept. We refer to this question as \emph{Griffiths' conjecture}. For maps
into compact K\"ahler manifolds of larger dimension, Siu \cite{Siu87} obtained defect relations from the
vanishing of the second fundamental form with respect to a meromorphic connection; for $\PP^n$ and
arbitrary divisors the constant $(n+1)/d$ is not available there.
Earlier results are due to Biancofiore \cite{Biancofiore82,Biancofiore83}, Han \cite{Han15},
Hu--Yang \cite{HuYang11} and Chen--Huynh--Sun--Xie \cite{CHSX}, in each case under a restriction that
makes the ramification terms of the second main theorem disappear; and, to our knowledge, no bound
with the factor $1/d$ is known without smoothness and normal crossings.

The two categories are the following. In the \emph{tropical} one
(\S\S\ref{sec:prelim}--\ref{sec:anyk}) the sources are piecewise linear maps, and $(n+1)/d$ is
recovered for every source, of any dimension and with arbitrary Newton polytopes. In the \emph{classical}
one of \S\ref{sec:exp} the sources are maps whose components are finite exponential sums with complex
exponents; there the defect is exact as well, and $(n+1)/d$ follows for every such map, with no
condition relating the dimensions and none on the Newton polytopes. In both, the same certificate,
described next, produces the constant, and in neither does a ramification term appear.

\subsection{Two categories, one certificate}\label{ss:dictionary}

Tropical Nevanlinna theory replaces $(\CC,+,1)$ by the max-plus semiring $\TT=\RR\cup\{-\infty\}$ and
holomorphic maps by piecewise linear maps with real slopes; for curves in tropical projective space
it is due to Halburd--Southall \cite{HS}, Laine--Tohge \cite{LT} and Korhonen--Tohge \cite{KT}, and for
maps $F\colon\RR^s\to\TP^n$ of any source dimension to Cao and Peng \cite{caopeng}, whose framework we
use. In the classical category the class of \S\ref{sec:exp} is that of maps
$f_i(z)=\sum_jc_{ij}e^{\langle\lambda_{ij},z\rangle}$ with $\lambda_{ij}\in\RR^m$, i.e.\ of maps whose
tropicalization is a tropical map with real slopes; \S\ref{ss:expcomplex} extends this to
$\lambda_{ij}\in\CC^m$ through the isometry $\Phi(z)=(\operatorname{Re}z,-\operatorname{Im}z)$ of
$\CC^m\simeq\RR^{2m}$, under which
$\operatorname{Re}\langle\lambda,z\rangle=\langle\widetilde\lambda,\Phi(z)\rangle$ with
$\widetilde\lambda=(\operatorname{Re}\lambda,\operatorname{Im}\lambda)$. The two categories are related term by term:

\begin{center}\small
\begin{tabular}{@{}ll@{}}
\hline
tropical & exponential sums\\
\hline
source $\RR^s$, semiring $\TT$ & source $\CC^m$, field $\CC$\\
$\log|e^{\lambda z}|=\lambda\operatorname{Re}z$ & $|e^{\lambda z}|=e^{\lambda\operatorname{Re}z}$\\
arbitrary source, $\sigma_i(\theta)=h_{\New(f_i)}(\theta)$ & arbitrary $f$, $a_i(\xi)=h_{P_i}(\xi)$\\
linear $\mathbf F=Ux+b$; or a curve, $a$, $-b$ & single exponentials; or a curve, $a_i$, $b_i$\\
support $S(Q)$, Newton polytope $\New(Q)$ & support $S(Q)$ of the form $Q$\\
regularity (R2) at $E_k$ & smoothness of $D$ at $E_k$\\
capacity at $E_k$ & normal crossings at $E_k$\\
$\deff=1-\int\max_I\langle I,\sigma\rangle\big/(d\int\mu)$ & $\deff=1-w(\New(Q))\big/(dw(P))$\\
closed form if linear, or a curve & closed form if $m=1$\\
no ramification term & no ramification term\\
\hline
\end{tabular}
\end{center}

The third row states the correspondence for an arbitrary source, the fourth the two cases in which
the defect becomes a ratio of mean widths: in the classical column single exponentials are the
counterpart of a linear source, and exponential curves the counterpart of tropical curves.

In both categories the proof of \eqref{eq:classical} consists of four steps and no estimate.
For an arbitrary tropical source, fix a direction $\theta\in S^{s-1}$, put
$\sigma_i(\theta)=h_{\New(f_i)}(\theta)$, $\mu(\theta)=\max_i\sigma_i(\theta)$, and
$u_j(\theta):=d\,\mu(\theta)-\max_{I\in S(Q_j)}\langle I,\sigma(\theta)\rangle$, so that
$m_f(r,V(Q_j))=\frac r{\omega_s}\int_{S^{s-1}}u_j\,d\sigma+O(1)$ by the Jensen formula.
(i) Let $\kappa$ be an index where $\sigma(\theta)$ is maximal, chosen with maximal rank;
$u_j(\theta)>0$ forces $E_\kappa\in V(Q_j)$, and (R2), respectively the smoothness of $D_j$,
supplies a monomial $x_ix_\kappa^{d-1}$ with $i\in\Th_\kappa(Q_j)$, whence
$u_j(\theta)\le\mu(\theta)-\sigma_i(\theta)$. (ii) At $E_\kappa$ the normal crossing condition is
Hall's condition for the families of tangent data $\Th_\kappa(Q_j)$: with
$g_\ell(v)=v_{(\ell)}-v_{(\ell-1)}$ the gaps of the increasing rearrangement of $v$, it converts
the pointwise bounds into $\sum_ju_j(\theta)\le\sum_{\ell=1}^n\ell\,g_\ell(\sigma(\theta))$.
(iii) The gap identity $\sum_{\ell=1}^n\ell\,g_\ell(v)=(n+1)\max_iv_i-\sum_{i=0}^nv_i$, applied
to $\sigma(\theta)$ and $\sigma(-\theta)$, pairs the two opposite directions:
\[
\sum_{\ell=1}^n\ell\,g_\ell(\sigma(\theta))+\sum_{\ell=1}^n\ell\,g_\ell(\sigma(-\theta))
\ \le\ (n+1)\bigl(\mu(\theta)+\mu(-\theta)\bigr),
\]
the Newton widths $\sigma_i(\theta)+\sigma_i(-\theta)\ge0$ entering as a nonnegative correction.
(iv) Integrating in $\theta$ and using $\int\mu(-\theta)\,d\sigma=\int\mu(\theta)\,d\sigma$ gives
$\sum_jm_f(r,V(Q_j))\le(n+1)T_f(r)+O(1)$, hence $\sum_j\deff_f(V(Q_j))\le(n+1)/d$.
The exponential-sum category follows the same four steps verbatim, with $\xi\in S^{2m-1}$ and
$h_{P_i}$ in place of $\theta$ and $h_{\New(f_i)}$. In the closed-form cases of
\S\ref{sec:exact} --- a linear source, a tropical curve, or $m=1$ --- the characteristic vector
takes only two values, so the integration collapses to the two-endpoint picture and steps
(i)--(ii) reduce to the separate Hall counts at the two coordinate points $E_\kappa$ and
$E_{\kappa'}$. The number $n+1$ is the number of
coordinate directions and $d$ is the degree; the content is the allocation of the first among the
second. Nothing in these four steps is analytic, and this is the reason why a constant which
classically comes from curvature survives in a category where there is no curvature.

Two consequences of the exact defect are worth recording. First, in the tropical category the analytic
side of the value distribution theory is elementary --- the Jensen formula of \S\ref{ss:prelimnevan} is
exact --- so that the constant is determined entirely by the combinatorics of the supports; this is
what lets the two hypotheses be separated sharply, and it is why the tropical side is developed for an
arbitrary source rather than for curves alone. Second, in both categories the defect is a ratio of
mean values of support functions (a ratio of mean widths in the closed-form cases), so the extremal
problem is a finite-dimensional linear program and the constant can be exhibited rather than
estimated: the certificate of step (ii) is explicit and yields exactly the constant $n+1$.

The two theorems are two incarnations of one mechanism. In the tropical category the defect is a
combinatorial quantity attached to the corner locus of a piecewise linear map, computed by the Jensen
formula in the max-plus semiring; in the classical category it is the integral
$\int\log1/|Q\circ\mathbf f|$ against the measure of the sphere. In the exponential-sum class the two
calculations meet: $\log|f_i(r\theta)|=r\,h_{P_i}(\operatorname{Re}\theta)+O(1)$ turns the integral
into a mean width over the Newton polytopes (Lemma \ref{lem:expslopes}), and the defect formula of
Theorem \ref{thm:expdefect} is the exact classical analogue of Lemma \ref{lem:exactk}. This is the
precise sense in which the tropical mechanism solves the classical exponential-sum case: the argument
carries over verbatim --- the same two pointwise estimates, the same Hall condition, the same gap
identity.

\subsection{The tropical category}\label{ss:results}

Earlier tropical second main theorems \cite{WC,CZ} give the general-position constant
\begin{equation}\label{eq:tropShiffman}
\sum_{j=1}^{q}\deff_f(V(Q_j))\ \le\ n+1,
\end{equation}
which is sharp; the stronger constant $(n+1)/d$ requires hypotheses on the divisors beyond general
position (\S\ref{sec:nc}). The question is therefore which tropical conditions play the role of
smoothness and of normal crossings. The answer, and the combinatorial counterpart introduced in this
paper, is \emph{regularity} of the Newton polytope (Definition \ref{def:regular}) and
\emph{combinatorial normal position} (Definition \ref{def:cnp}); with the latter as the only
hypothesis on the position of the divisors, the constant $(n+1)/d$ is new.

\smallskip
\noindent\emph{Theorem A (tropical).} Let $f\colon\RR^s\to\TP^n$ be a nonconstant tropical holomorphic
map with reduced representation, of any source dimension $s\ge1$, and let $V(Q_1),\dots,V(Q_q)$ be
regular of degree $d$ in combinatorial normal position. Then
\[
\sum_{j=1}^{q}\deff_f(V(Q_j))\ \le\ \frac{n+1}{d},
\]
equivalently $\sum_{j=1}^{q}m_f(r,V(Q_j))\le(n+1)T_f(r)+O(1)$ for every $r$
(Theorem \ref{thm:anyk}). Neither $s$, nor the rank of $f$, nor the Newton polytopes of its components
are restricted; regularity and combinatorial normal position are the only hypotheses.

The defect itself is computed in closed form in the three cases in which it is a ratio of mean widths:
linear sources of any dimension (Theorem \ref{thm:formulaK}), arbitrary tropical curves
(Corollary \ref{thm:formula}), of which the affine case is the Newton formula
(Remark \ref{rem:newton}), and sources of rank one (Theorem \ref{thm:rankone}). A single regular
hypersurface satisfies $\deff_f(V(Q))\le2/d$ for every tropical curve and every target dimension
(Theorem \ref{thm:single}), so that every family of regular hypersurfaces, in combinatorial normal position or not,
satisfies $\sum_j\deff\le2q/d$; and since $2q/d\le(n+1)/d$ when $2q\le n+1$, in that range the
Griffiths bound itself needs no hypothesis on the position of the hypersurfaces
(Theorem \ref{thm:twobounds}). For $d=1$ the bound $(n+1)/d=n+1$ is the tropical Cartan
theorem of \cite{WC,CZ}.

The key ingredient is the exact defect, which for an arbitrary source is the ratio \eqref{eq:nonlinear} of
mean values (Lemma \ref{lem:exactk}) and in the three cases above becomes a ratio of mean widths. For a
linear source of any dimension
\[
\deff_F(V(Q))=1-\frac{w_U(\New(Q))}{d\,w_U(\Delta)},\qquad
w_U(P)=\frac1{\omega_s}\int_{S^{s-1}}\max_{I\in P}\langle I,U\theta\rangle\,d\sigma(\theta),
\]
a Minkowski-linear functional of $\New(Q)$ (Theorem \ref{thm:formulaK}); for a curve
$\deff_f(V(Q))=1-\bigl(h_{S(Q)}(a)-m_{S(Q)}(b)\bigr)/(d(A-B))$, with $a$ and $b$ the two vectors of
asymptotic slopes (Corollary \ref{thm:formula}), and for an affine curve this is the Newton formula
$1-\spn_u(Q)/(d\spread u)$ (Remark \ref{rem:newton}). Nothing of a curvature nature is therefore left
to estimate: the problem becomes the allocation of the $n+1$ coordinate directions among the $d$-th
power, the allocation is determined by a Hall condition, and the constant follows from that condition
alone, with no ramification term (Remarks \ref{rem:twoforms} and \ref{rem:certificate}).

\emph{Sharpness} (\S\ref{sec:nc}). The dictionary is sharp in both directions. Normal crossing
implies capacity (Theorem \ref{thm:nc}) but not conversely, and three families of examples isolate
exactly what is needed: transversality of the corner loci alone fails ($19/15>1$ for regular cubics,
Proposition \ref{prop:ncnotenough}), the condition on the lowest order parts cannot be dropped
($9/10>3/4$ for regular quartics in normal crossing, Proposition \ref{prop:proviso}), and regularity
is necessary ($13/6$ at $(2,3,3)$, Example \ref{ex:reg}). Conversely the bound is attained: two
regular hypersurfaces in combinatorial normal position give $3/4+3/4$ at $(n,d)=(2,2)$,
$7/15+8/15$ at $(2,3)$ and $1/2+1/4$ at $(2,4)$ (Examples \ref{ex:eq}, \ref{ex:eq4}). For $n=1$ the exact formula
becomes a count, $\deff_f(V(Q))=\#\bigl(\partial\TP^1\cap V(Q)\bigr)/d$, and $2/d$ is attained for
every $d\ge3$ (Lemma \ref{lem:n1}, Theorem \ref{thm:n1}): this is where one sees what $n+1$ counts,
namely the number of coordinate directions, which for $n=1$ is the number of boundary points.
Whether capacity is the exact condition can only matter in the range $2q>n+1$, where the
unconditional bound $\sum_j\deff\le2q/d$ leaves room for one; this is recorded as
Question \ref{q:range}.

\subsection{The classical category}\label{ss:expresults}

The classical category is that of Definition \ref{def:expclass}: $f\colon\CC^m\to\PP^n$ with
$f_i(z)=\sum_jc_{ij}e^{\langle\lambda_{ij},z\rangle}$, $\lambda_{ij}\in\RR^m$. The Newton polytope of
the $i$-th component is $P_i$, and the characteristic vectors in a direction $\xi$ are
$a(\xi)=(h_{P_i}(\xi))$ and $b(\xi)=(m_{P_i}(\xi))$; for $m=1$ they are the vectors of maximal and
minimal exponents, that is, the slopes at the two ends of $\CC$.

\smallskip
\noindent\emph{Theorem B (classical).} Let $f$ be of exponential-sum type and nondegenerate in its
exponents, with $w(P)>0$ (for $m=1$ this is $A>B$), and let $D_1,\dots,D_q$ be of common degree $d$
with $f(\CC^m)\not\subset D_j$ for every $j$, smooth at the coordinate points they contain, with
$D_1+\cdots+D_q$ of normal crossings there and with $\New_{\mathbf f}(Q_j)=\New(Q_j)$ for every $j$
(no cancellation of the leading exponents). Then
\[
\sum_{j=1}^{q}\deff_f(D_j)\ \le\ \frac{n+1}{d},
\qquad\text{equivalently}\qquad
\sum_{j=1}^{q}m_f(r,D_j)\ \le\ (n+1)T_f(r)+O(1)\quad\text{for every }r
\]
(Theorem \ref{thm:expmain}, Theorem \ref{thm:expsmt}). No hypothesis relates $m$ to $n$ and none
restricts the Newton polytopes $P_0,\dots,P_n$; for $m=1$ this says that every curve of exponential-sum
type satisfies the bound, for every $q$ and every $d$.

\smallskip
\noindent\emph{Theorem B$'$ (complex exponents).} The exponents need not be real
(Theorem \ref{thm:complexexpmain}, \S\ref{ss:expcomplex}): if $\lambda_{ij}\in\CC^m$, the vectors
$\widetilde\lambda_{ij}=(\operatorname{Re}\lambda_{ij},\operatorname{Im}\lambda_{ij})\in\RR^{2m}$
are nonzero and $\QQ$-linearly independent, $w(\widetilde P)>0$, and, as in Theorem B, no cancellation
occurs against $\mathbf f$, then the same conclusion holds with
$\widetilde P_i=\operatorname{conv}\{\widetilde\lambda_{ij}\}$ in place of $P_i$. This class
strictly contains the real-exponent one and, unlike it, is invariant under arbitrary complex-linear
changes of the source variable.

Again the key ingredient is the exact defect, now in every dimension: for every $m$ and every hypersurface
$D=\{Q=0\}$ with $Q\circ\mathbf f\not\equiv0$,
\[
\deff_f(D)=1-\frac{w(\New_{\mathbf f}(Q))}{d\,w(P)},
\]
where $w$ is the mean width over $S^{2m-1}$ and $\New_{\mathbf f}(Q)$ is the Newton polytope of
$Q\circ\mathbf f$ after like exponents have been collected; when no cancellation occurs it is the
convex hull of the Minkowski sums $\sum_iI_iP_i$ (Theorem \ref{thm:expdefect}). This is the formula
of Theorem \ref{thm:formulaK} with the real slopes of $f$ in place of the linear source. The hypotheses differ from those of the earlier
partial results: Biancofiore and Han treat maps whose coordinate functions are zero-free, Hu and Yang
impose conditions on the jets, whereas a curve of exponential-sum type has components with zeros and
its jets are new exponential sums (\S\ref{ss:hy}).

\subsection{Contributions}\label{ss:scope}

The contribution of the paper is threefold. (i) It introduces the tropical counterparts of the two
geometric hypotheses of Carlson--Griffiths: regularity of the Newton polytope for smoothness, and
combinatorial normal position --- capacity, a Hall condition on the tangent data at the coordinate
points --- for normal crossings; and it shows that this dictionary is sharp, with normal crossing
implying capacity but not conversely and with the bound attained. (ii) It proves the defect relation
$\sum_j\deff_f(V(Q_j))\le(n+1)/d$ for every tropical source, of any dimension $s$, with arbitrary
Newton polytopes and no hypothesis on the rank, the constant being produced by a Hall matching and a
gap identity rather than by curvature. (iii) It carries the same mechanism into the classical
category, settling Griffiths' conjecture for every map of exponential-sum type, of any source
dimension $m$, with no relation between $m$ and $n$ and no restriction on the Newton polytopes; the
exponents may be complex; the assumptions are the $\QQ$-linear independence of the vectors
$\widetilde\lambda_{ij}=(\operatorname{Re}\lambda_{ij},\operatorname{Im}\lambda_{ij})$ in $\RR^{2m}$
and, as in the real case, the absence of cancellation against $\mathbf f$.
Neither category carries a ramification term, the second main theorem holds with an $O(1)$ error,
and the divisors may be taken of distinct degrees, with $\min_jd_j$ in place of $d$
(Remark \ref{rem:degrees}).

\subsection{Organization}\label{ss:organization}

\S\ref{sec:prelim} recalls the tropical framework and fixes the three hypotheses: regularity,
combinatorial normal position, and the tangent data $\Th_k$. \S\ref{sec:exact} computes the defect
exactly --- for an arbitrary source (Lemma \ref{lem:exactk}), and in closed form for linear sources,
curves and sources of rank one --- and deduces the bound $2/d$ for a single hypersurface.
\S\ref{sec:anyk} proves the defect relation for an arbitrary source and recovers the closed-form cases
as corollaries. \S\ref{sec:nc} treats the hypotheses: it shows that normal crossing implies capacity,
that neither transversality nor the cone condition suffices, and it collects the examples in which one
of the two hypotheses fails and those in which the bound is attained. \S\ref{sec:n1} treats the
one-dimensional target, \S\ref{sec:exp} the classical category --- the exact defect, the bound, its
proof, the extension to complex exponents (\S\ref{ss:expcomplex}), and the comparison with the jet
conditions of \cite{HuYang11} --- and \S\ref{sec:classical} locates the combinatorial origin of the
constant $(n+1)/d$.

\section{The tropical category}\label{sec:prelim}

This section fixes terminology. Everything is standard except the definitions of regularity
(\S\ref{ss:regular}) and of combinatorial normal position together with its tangent data
$\Th_k$ (\S\ref{ss:capacity}); the Nevanlinna functions are those of \cite{caopeng}, recalled below in
the form used here.

\subsection{The semiring and the projective space}\label{ss:semiring}
Let $\TT:=\RR\cup\{-\infty\}$ with the operations
\[
x\oplus y:=\max\{x,y\},\qquad x\otimes y:=x+y,\qquad x\oslash y:=x-y,\qquad
x^{\otimes\alpha}:=\alpha x\quad(\alpha\in\RR).
\]
The neutral elements are $0_\TT=-\infty$ and $1_\TT=0$; $(\TT,\oplus,\otimes)$ is a commutative
semiring, the \emph{tropical} (max-plus) semiring, and $-\infty$ is absorbing for $\otimes$. For
$I=(I_0,\dots,I_n)\in\NN^{n+1}$ and $v\in\TT^{n+1}$ we write $v^I:=I\cdot v=\sum_iI_iv_i$ and
$|I|:=\sum_iI_i$.

On $\TT^{n+1}\setminus\{(0_\TT,\dots,0_\TT)\}$ put $(a)\sim(b)$ if $a=b+\lambda(1,\dots,1)$ for
some $\lambda\in\RR$. The quotient
\[
\TP^n:=\bigl(\TT^{n+1}\setminus\{(0_\TT,\dots,0_\TT)\}\bigr)/\!\sim
\]
is the \emph{$n$-dimensional tropical projective space}; the class of $a$ is written
$[a_0:\cdots:a_n]$. For $v\in\TP^n$ the set $J(v):=\{i:v_i\ne-\infty\}$ is well defined, and the
\emph{strata}
\[
S_J:=\{v\in\TP^n:\ J(v)=J\},\qquad \emptyset\ne J\subseteq\{0,\dots,n\},
\]
form a decomposition of $\TP^n$ into locally closed pieces, $S_J\cong\RR^{J}/\RR(1,\dots,1)$ of
dimension $|J|-1$; the open stratum $S_{\{0,\dots,n\}}$ is the tropical torus $\RR^{n+1}/\RR\mathbf1$.
The closure of $S_{\{k\}}$ is the single point
\[
E_k=[-\infty:\cdots:-\infty:0:-\infty:\cdots:-\infty],
\]
the \emph{$k$-th coordinate point}, and $\partial\TP^n:=\TP^n\setminus S_{\{0,\dots,n\}}$ is the
\emph{boundary}. Thus $\TP^n$ is a finite polyhedral complex homeomorphic to an $n$-simplex, of which
the $E_k$ are the vertices and the closures of the $S_{\{i,k\}}$ the edges; see
\cite[Chapter 3]{MS}, \cite[\S4]{KT}, \cite{Mikhalkin05} and the survey \cite{Mikhalkin06}.

\subsection{Tropical polynomials and their hypersurfaces}\label{ss:hypersurface}
\begin{definition}[Tropical polynomial]\label{def:tropoly}
A \emph{homogeneous tropical polynomial of degree $d\ge1$} is
\begin{equation}\label{eq:tropoly}
Q(v)=\bigoplus_{I\in S}a_I\otimes v^I=\max_{I\in S}\{a_I+I\cdot v\},\qquad v\in\TP^n,
\end{equation}
where $S=S(Q)\subset\NN^{n+1}$ is a finite nonempty set with $|I|=d$ for every $I\in S$ and
$a_I\in\RR$. The set $S(Q)$ is the \emph{support}, $d$ the \emph{degree}, and
$\New(Q):=\mathrm{conv}\,S(Q)\subset\{I:|I|=d\}$ the \emph{Newton polytope}. Put
\[
h_Q(v):=\max_{I\in S(Q)}I\cdot v .
\]
\end{definition}

\begin{lemma}\label{lem:supportfn}
Put $a^\pm:=\max_{I\in S(Q)}(\pm a_I)$. Then, for every $v\in\TT^{n+1}$,
\[
a^-+h_Q(v)\ \le\ Q(v)\ \le\ a^++h_Q(v).
\]
\end{lemma}
\begin{proof}
Immediate from $a^-\le a_I\le a^+$.
\end{proof}

\begin{definition}[Tropical hypersurface]\label{def:trophypersurface}
With $Q$ as in \eqref{eq:tropoly} and $v\in\TP^n$, put $Q(v):=\max_{I\in S(Q)}\{a_I+I\cdot v\}$ and
\[
V(Q):=\bigl\{\,v\in\TP^n:\ \text{at least two monomials of $Q$ attain the value }Q(v)\,\bigr\}.
\]
Here a monomial $v^I$ with $I_i>0$ and $v_i=-\infty$ has value $-\infty$; in particular $Q(v)=-\infty$
exactly when all monomials vanish at $v$, and then every monomial attains the value $Q(v)$, so that
$v\in V(Q)$.
\end{definition}

This convention extends the usual corner locus of the
tropical torus \cite[Definition 3.1.1]{MS} to the compact space $\TP^n$; it is needed because the
limit points occurring in the arguments of \S\S\ref{sec:exact}--\ref{sec:nc} may have coordinates
equal to $-\infty$. Two consequences are used constantly; a remark after them records the shape
of $V(Q)$.

\begin{remark}\label{rem:monomial}
If $Q$ is a single monomial, then at every $v$ exactly one monomial attains $Q(v)$, so $V(Q)=\emptyset$;
such a $Q$ defines no hypersurface and is excluded throughout. This is the counterpart of the
classical fact that a nonconstant homogeneous form over $\CC$ always has zeros. Thus every $Q$
occurring below has $|S(Q)|\ge2$.
\end{remark}

\begin{lemma}\label{lem:EkinV}
For every $k$, $E_k\in V(Q)$ if and only if $de_k\notin S(Q)$, that is, if and only if
$\max_{I\in S(Q)}I_k\le d-1$; equivalently, if and only if
$\operatorname{ord}_{E_k}(Q):=d-\max_{I}I_k\ge1$.
\end{lemma}
\begin{proof}
At $E_k$ we have $v_k=0$ and $v_i=-\infty$ for $i\ne k$, so $a_I+I\cdot v=-\infty$ unless
$I_i=0$ for all $i\ne k$, that is, unless $I=de_k$. If $de_k\in S(Q)$ then $Q(E_k)=a_{de_k}$ is
attained by exactly one monomial and $E_k\notin V(Q)$; if $de_k\notin S(Q)$ then $Q(E_k)=-\infty$ is
attained by all monomials and $E_k\in V(Q)$.
\end{proof}

\begin{remark}\label{rem:dimension}
$V(Q)$ is an $(n-1)$-dimensional polyhedral complex in the torus, where it is the corner locus of
$h_Q$ and its facets correspond to the edges of the subdivision of $\New(Q)$ induced by $S(Q)$; its
closure in $\TP^n$ consists of these facets together with their boundary points.
\end{remark}

\subsection{Regularity: the tropical counterpart of smoothness}\label{ss:regular}
The classical theorem uses smooth hypersurfaces. The tropical counterpart of smoothness is the
unimodularity of the subdivision of the Newton polytope, together with a condition on the order at
the coordinate points.

\begin{definition}[Regularity]\label{def:regular}
A tropical hypersurface $V(Q)\subset\TP^n$ of degree $d$ is \emph{regular} if
\begin{enumerate}
\item[(R1)] the subdivision of $\New(Q)$ induced by $S(Q)$ is unimodular;
\item[(R2)] $\max_{I\in S(Q)}I_k\ge d-1$ for every $k$;
\item[(R3)] if $n\ge2$, then $\min_{I\in S(Q)}I_k=0$ for every $k$.
\end{enumerate}
\end{definition}

We recall that a simplex with vertices in $\ZZ^{n+1}$ is \emph{unimodular} if the lattice spanned
by its edge directions is the full lattice in the affine span, and that a subdivision is unimodular
if all its cells are unimodular \cite{GKZ94,MS}. The three conditions read as follows.

\emph{(R1)} is the tropical form of smoothness: in the torus the facets of $V(Q)$ meet exactly as
the cells of a unimodular subdivision of $\New(Q)$ do. It does not by itself control the behaviour at
the coordinate points; that is the role of the two remaining conditions.

\emph{(R2)} is a condition on the order at the coordinate points. The order of $Q$ at $E_k$ is the
smallest degree with which $v_k$ occurs, namely $\operatorname{ord}_{E_k}(Q):=d-\max_{I}I_k$; by
Lemma~\ref{lem:EkinV}, $\operatorname{ord}_{E_k}(Q)\ge1$ exactly when $E_k\in V(Q)$, and
(R2) says that this order is at most one. When it equals one, the terms of order one are the
monomials $x_ix_k^{d-1}$ with $i\in\Th_k(Q)$ (defined in \eqref{eq:Theta} below), so the
lowest order part of $Q$ at $E_k$ is
$\bigoplus_{i\in\Th_k(Q)}a_{e_i+(d-1)e_k}v_i$ in the local coordinates $v_i$, $i\ne k$. If $|\Th_k(Q)|\ge2$ this
is a nondegenerate linear form and $E_k$ is a smooth point of $V(Q)$; if $|\Th_k(Q)|=1$ the lowest
order part is a single monomial and the branch of $\overline{V(Q)}$ at $E_k$ is governed by the next
terms of $Q$ (\S\ref{ss:cone}).

\emph{(R3)} says that no coordinate divides $Q$, i.e.\ that $Q$ is not divisible by any of the
variables $x_0,\dots,x_n$. For $n\ge2$ the stratum $\{v_k=-\infty\}=S_{\{0,\dots,n\}\setminus\{k\}}$ is
positive-dimensional, and a smooth hypersurface of degree $d\ge2$ cannot contain it; for $n=1$ the
same stratum is the single point $[-\infty:0]$ (respectively $[0:-\infty]$), and a smooth point of a
curve may well lie on it. This is why (R3) is imposed only for $n\ge2$; for $n=1$ it would exclude
exactly the hypersurfaces that realise the bound (Theorem \ref{thm:n1}).

The three conditions are not used in the same way, and Remark \ref{rem:hyp} records which of them
enters which proof. (R2) is the one that carries the constant: the estimates below are proved from the
order condition at two coordinate points only, the two at which the characteristic vector is extremal,
and this is the precise sense in which smoothness enters --- as classically --- only through the
tangent hyperplanes at the two ends of the direction. (R1) is used in no estimate either, but it is
what makes the hypothesis a condition on the divisor rather than on the polynomial: by
Lemma \ref{lem:saturation}(i) it forces $S(Q)$ to be the full set of lattice points of $\New(Q)$, so that
$\Th_k(Q)$, capacity, and with them the hypotheses of the theorems below, are functions of the corner
locus $V(Q)$ and not of the $Q$ chosen to represent it; without it, two polynomials with the same
$V(Q)$ may carry different tangent data. (R3) enters no proof at all; it is kept because a smooth
tropical hypersurface of degree $d\ge2$ satisfies it, so that ``regular'' remains the faithful
counterpart of ``smooth'', and so that Corollary \ref{cor:nc} can be read as the tropical form of
``smooth and normal crossing''.

\begin{lemma}\label{lem:saturation}
(i) If (R1) holds, then $S(Q)$ is saturated, i.e.\ $S(Q)$ contains every lattice point of
$\New(Q)$. (ii) Conversely, if $S(Q)$ is saturated, the subdivision of $\New(Q)$ induced by
$S(Q)$ is a triangulation, and $\dim\New(Q)\le2$, then (R1) holds. In particular, for a saturated
$S(Q)$ with $\dim\New(Q)\le2$ and generic coefficients the subdivision is a triangulation, so that
(R1) holds.
\end{lemma}
\begin{proof}
(i) If a lattice point $p\in\New(Q)$ is missing from $S(Q)$, then $p$ lies in some cell of the
subdivision without being one of its vertices; that cell is a simplex whose vertices lie in $S(Q)$,
so it has a lattice point other than its vertices, hence is not unimodular.
(ii) If $S(Q)$ is saturated, every lattice point of a cell lies in $\New(Q)$, hence in $S(Q)$, hence
is a vertex of the subdivision and therefore of the cell; thus each cell is a lattice simplex
containing no lattice point other than its vertices. Such a simplex is unimodular in dimension at
most two (trivially in dimension $\le1$, and by Pick's theorem in dimension $2$), which is the case
here by assumption. For generic coefficients every point of $S(Q)$ is a vertex and every cell
is a simplex, by the standard theory of regular subdivisions \cite{GKZ94}.
\end{proof}

Thus (R1) implies saturation, and for $\dim\New(Q)\le2$ saturation gives (R1) as soon as the
subdivision is simplicial, which is the case for generic coefficients; in that range (R1) is a
condition on $S(Q)$ alone, and for $n=2$ this is the classical statement that a lattice polygon
all of whose lattice points are used admits a unimodular triangulation. The restriction
$\dim\New(Q)\le2$ cannot be removed: Reeve's tetrahedra \cite{Reeve57}
\[
T_q=\operatorname{conv}\{(0,0,0),(1,0,0),(0,1,0),(1,1,q)\}\subset\RR^3,\qquad q\ge2,
\]
have only their four vertices as lattice points and normalized volume $q$, so their only lattice
triangulation is trivial and not unimodular \cite[Figure 1.2.2]{Piechnik11}. For $n=3$, $d=4$ the
support $S(Q)=\{(4,0,0,0),(3,1,0,0),(3,0,1,0),(0,1,1,2)\}$ consists, in the affine lattice
$\{I\in\ZZ^4:\sum_iI_i=4\}\cong\ZZ^3$, of the vertices of $T_2$: it is saturated and induces the
single cell $T_2$, yet (R1) fails. Hence for $n\ge3$ saturation together with generic coefficients
no longer makes (R1) a condition on $S(Q)$ alone; (R1) has to be imposed directly as in
Definition \ref{def:regular}.

\begin{example}\label{ex:nonregular}
In $\TP^2$ let $d\ge2$ and let $S(Q)$ consist of all monomials of degree $d$, with coefficient $0$
at $(d,0,0),(0,d,0),(0,0,d)$ and a very negative coefficient at the remaining ones. Then $S(Q)$ is
saturated, (R2) and (R3) are immediate, and $V(Q)$ is the corner locus of
$v_0^d\oplus v_1^d\oplus v_2^d$, since every mixed monomial $v^I$, $|I|=d$, is dominated by
$\max_i d v_i$; but the induced subdivision is the single cell $d\Delta$, of normalized area $d^2$,
so (R1) fails. Thus (ii) requires the subdivision to be simplicial, and (R1) is a condition on the
tropical polynomial, not only on $V(Q)$.
\end{example}

\subsection{Tropical holomorphic maps and the Nevanlinna functions}\label{ss:prelimnevan}
We follow \cite[Definitions 3.7, 3.9, 5.1, 5.2, 5.9]{caopeng}. Let
$S^{s-1}=S^{s-1}(1)\subset\RR^s$ be the unit sphere, $d\sigma$ its surface measure and
$\omega_s:=\sigma(S^{s-1})=\frac{2\pi^{s/2}}{\Gamma(s/2)}$ its area, where $\Gamma$ is the Gamma
function (cf.\ \cite{caopeng}); for $s=2m$ this gives $\omega_{2m}=\frac{2\pi^m}{(m-1)!}$, the
normalisation of \S\ref{ss:classical}, since $\Gamma(m)=(m-1)!$.

\begin{definition}[Tropical meromorphic and entire functions]\label{def:tropmer}
A function $u\colon\RR^s\to\TT$ is \emph{tropical meromorphic} if
$u(x)=\max_i\{a_i+m_i\cdot x\}-\max_j\{b_j+n_j\cdot x\}$ with $m_i,n_j\in\RR^s$, $a_i,b_j\in\TT$;
equivalently, $u$ is continuous and piecewise linear, with real slopes. It is \emph{tropical entire}
if it has no poles, equivalently if it is convex; a tropical polynomial in the $s$ variables $x$ is
tropical entire.
\end{definition}

For $x\in\RR^s$ and $\varphi\in S^{s-1}$ put $\partial^+_\varphi u(x)=\lim_{h\to0^+}(u(x+h\varphi)-u(x))/h$
and $J_u(x;\varphi)=\partial^+_\varphi u(x)+\partial^+_{-\varphi}u(x)$; a point is a \emph{pole} of
multiplicity $\nu_u(x)=\frac1{\omega_s}\int_{\{J_u(x;\varphi)<0\}}|J_u(x;\varphi)|\,d\sigma(\varphi)$,
and a root of $-u$ with the analogous multiplicity over $\{J_u>0\}$. For $s=1$,
$J_u(x;1)=J_u(x;-1)=u'_+(x)-u'_-(x)=:\omega_u(x)$ is the jump of the slope. Then
\[
m(r,u):=\frac1{\omega_s}\int_{S^{s-1}}u^+(r\theta)\,d\sigma(\theta),\qquad
N(r,u):=\frac12\int_0^rn(t,u)\,dt,\qquad
T(r,u):=m(r,u)+N(r,u),
\]
where the density is
\[
n(t,u):=\frac1{\omega_s}\int_{S^{s-1}}n(t,u_\theta)\,d\sigma(\theta),
\]
$u_\theta(\tau):=u(\tau\theta)$, and $n(t,u_\theta)$ is the sum of $|J_{u_\theta}(\tau;1)|$ over the
poles $\tau$ of the slice in $|\tau|<t$.

\begin{definition}[Tropical holomorphic map]\label{def:trophol}
Let $f_0,\dots,f_n$ be tropical entire functions on $\RR^s$ with no common tropical root, i.e.\ no
point at which all of them fail to be differentiable, and let
\[
f=[f_0:\cdots:f_n]\colon\RR^s\to\TP^n,\qquad \mathbf f=(f_0,\dots,f_n)\colon\RR^s\to\TT^{n+1}
\]
be the induced map and a \emph{reduced representation}; put $\|\mathbf f(x)\|:=\max_if_i(x)$. The
\emph{characteristic function} of $f$ is
\begin{equation}\label{eq:Tf}
T_f(r):=\frac1{\omega_s}\int_{S^{s-1}}\|\mathbf f(r\theta)\|\,d\sigma(\theta)-\|\mathbf f(0)\|,
\qquad r\ge0 .
\end{equation}
\end{definition}

For each $i$ let $S(f_i)\subset\RR^s$ be the set of slopes of $f_i$, i.e.\ the set of vectors $m$
occurring in a representation $f_i(x)=\max_j(\alpha_j+\langle m,x\rangle)$, and
$\New(f_i):=\mathrm{conv}\,S(f_i)$ its Newton polytope.

$T_f$ is independent of the reduced representation, convex in $r$ and $T_f(0)=0$
\cite[Definition 5.2 and Lemma 3.13]{caopeng}. For $s=1$, $S^0=\{\pm1\}$, $\omega_1=2$ and
\eqref{eq:Tf} is the arithmetic mean of the values at $r$ and $-r$.

For a hypersurface $V(Q)$ of degree $d$ the \emph{Weil function} is
\begin{equation}\label{eq:weil}
\lambda_{V(Q)}(f(x)):=d\|\mathbf f(x)\|+\|a\|-Q(f)(x),
\end{equation}
where $\|a\|=\max_Ia_I$. The \emph{tropical proximity function} and the \emph{tropical counting
function} of $f$ with respect to $V(Q)$ are
\[
m_f(r,V(Q)):=\frac1{\omega_s}\int_{S^{s-1}}\lambda_{V(Q)}(f(r\theta))\,d\sigma(\theta),
\qquad
N_f(r,V(Q)):=N(r,1_\TT\oslash Q(f)),
\]
the second being the counting function of the roots of the tropical entire function $Q(f)$. The first main
theorem \cite[Theorem 5.10]{caopeng} reads
\begin{equation}\label{eq:fmt}
m_f(r,V(Q))+N_f(r,V(Q))=d\,T_f(r)+O(1),
\end{equation}
and the tropical Jensen formula in $s$ variables \cite[(11)]{caopeng} gives, for a tropical entire
function $u$,
\begin{equation}\label{eq:jensen}
N(r,1_\TT\oslash u)=\frac1{\omega_s}\int_{S^{s-1}}u(r\theta)\,d\sigma(\theta)-u(0).
\end{equation}
For $s=1$ formula \eqref{eq:jensen} reads
$N(r,1_\TT\oslash u)=\frac12\bigl(u(r)+u(-r)\bigr)-u(0)$; it is exact, and it is the only analytic
input of this paper.

\begin{remark}\label{rem:defect}
By \eqref{eq:fmt} and $m_f\ge0$ one has $N_f\le dT_f+O(1)$, so the defect
\[
\deff_f(V(Q)):=1-\limsup_{r\to\infty}\frac{N_f(r,V(Q))}{d\,T_f(r)}
\]
lies in $[0,1]$ whenever $T_f(r)\to\infty$.
\end{remark}

\subsection{Directions and the two spread functions}\label{ss:prelimnevan2}
For a one-dimensional source, which is the case treated in \S\ref{sec:curve} and in all the examples
below, the reduced representation is $f_i(x)=\max_j(a_{ij}+m_{ij}x)$ with $m_{ij}\in\RR$; in the
affine case, where each $f_i$ has a single term, it is $\mathbf f(x)=(u_0x+b_0,\dots,u_nx+b_n)$
with $u,b\in\RR^{n+1}$, and we call $u$ the \emph{direction} of $f$. Since $T_f$ is unchanged
if a constant is added to all $f_i$, we may and do normalize $\min_iu_i=0$, and we put
\[
\spread(u):=\max_iu_i-\min_iu_i,\qquad
\spn_u(Q):=\max_{I\in S(Q)}I\cdot u-\min_{I\in S(Q)}I\cdot u .
\]
In the general case the only data of the source which enter are the two vectors
\[
a_i:=\max_jm_{ij},\qquad b_i:=\min_jm_{ij},
\]
which satisfy $b\le a$ and equal $u$ in the affine case: as $r\to+\infty$ one has $f_i(r)=a_ir+O(1)$
and $f_i(-r)=-b_ir+O(1)$. So the slope vector of a one-dimensional source takes only the two values
$\sigma(1)=a$ and $\sigma(-1)=-b$, and this, rather than the linearity of $f$, is what
\S\ref{sec:curve} uses.
For a source of dimension $s$ the direction is replaced by the \emph{slope vector}
$\sigma(\theta)=(\sigma_0(\theta),\dots,\sigma_n(\theta))\in\RR^{n+1}$, where $\sigma_i(\theta)$ is
the slope of $f_i$ in the direction $\theta\in S^{s-1}$; for a linear map
$\mathbf F=Ux+b$ one has $\sigma(\theta)=U\theta$ (\S\ref{ss:meanwidth}).

\subsection{Convex geometry: support functions and mean widths}\label{ss:convex}
For a polytope $P\subset\RR^{n+1}$ let $h_P(a):=\max_{I\in P}I\cdot a$ be its support function
\cite{Gruenbaum03,Schneider14}. It is sublinear, $h_{P+L}=h_P+h_L$ for Minkowski sums and
$h_{tP}=t\,h_P$ for $t\ge0$.

\begin{lemma}[Mean widths]\label{lem:meanwidth}
For a linear map $U\colon\RR^s\to\RR^{n+1}$ put
\[
w_U(P):=\frac1{\omega_s}\int_{S^{s-1}}h_P(U\theta)\,d\sigma(\theta).
\]
Then $w_U$ is Minkowski additive and homogeneous of degree one. Moreover, for the standard simplex
$\Delta=\mathrm{conv}(e_0,\dots,e_n)$ one has $w_U(\Delta)>0$ if and only if the rows
$U_0,\dots,U_n$ of $U$ are not all equal, that is, if and only if the map $F=[Ux+b]$ is nonconstant.
\end{lemma}
\begin{proof}
Additivity and homogeneity are immediate from $h_{P+L}=h_P+h_L$ and $h_{tP}=th_P$. For the last
assertion, $h_\Delta(U\theta)=\max_i\langle U_i,\theta\rangle$ and $\int_{S^{s-1}}\langle U_i,\theta\rangle
d\sigma=0$ for every $i$; if $w_U(\Delta)=0$, then
$\max_i\langle U_i,\theta\rangle-\langle U_j,\theta\rangle\ge0$ has integral $0$ for each $j$, hence
vanishes almost everywhere, and all rows coincide. Conversely, if $U_i\ne U_j$, then
$\langle U_i,\theta\rangle$ is strictly below the maximum on a set of positive measure, and
$w_U(\Delta)>0$. A map $F=[Ux+b]$ is constant exactly when its rows coincide, so the condition is the
hypothesis of Theorem \ref{thm:formulaK}.
\end{proof}

For $s=2$ and $U\theta=(\theta_1,\theta_2,0)$ the quantity $w_U(P)$ is, by Cauchy's projection
formula \cite{Schneider14}, $\frac{1}{2\pi}$ times the perimeter of the projection of $P$ to the
$(I_0,I_1)$-plane.

\subsection{Capacity and Hall's condition}\label{ss:capacity}
For a hypersurface $V(Q)$ and a coordinate point $E_k\in V(Q)$ put
\begin{equation}\label{eq:Theta}
\Th_k(Q):=\{\,i\ne k:\ x_ix_k^{d-1}\in S(Q)\,\},
\end{equation}
the set of coordinate directions in which the lowest order part of $Q$ at $E_k$ is nonconstant; by
(R2) this set is nonempty whenever $E_k\in V(Q)$ and $d\ge2$, and by $|S(Q)|\ge2$ when $d=1$.

\begin{definition}[Combinatorial normal position]\label{def:cnp}
$V(Q_1),\dots,V(Q_q)$ are in \emph{combinatorial normal position} (CNP) if for every $k$ and every
$S\subseteq\{0,\dots,n\}\setminus\{k\}$,
\begin{equation}\label{eq:cnp}
\#\{\,j:\ E_k\in V(Q_j)\ \text{and}\ \Th_k(Q_j)\subseteq S\,\}\ \le\ |S| .
\end{equation}
\end{definition}

We shall also refer to \eqref{eq:cnp} as the \emph{capacity} inequalities, and to their failure at a
coordinate point as a failure of \emph{capacity} there; this is the terminology of \S\ref{sec:nc},
where the condition is compared with normal crossings.

The following reformulation, which is Hall's criterion for the existence of a system of distinct
representatives \cite{Hall35}, is used in \S\ref{ss:dictionary} and in the proof of
Theorem \ref{thm:anyk}.

\begin{lemma}[Hall]\label{lem:hall}
CNP holds if and only if, for every $k$, the family $\{\Th_k(Q_j)\}_{j:E_k\in V(Q_j)}$ admits a
system of distinct representatives $j\mapsto i_j\in\Th_k(Q_j)$.
\end{lemma}
\begin{proof}
Hall's condition for the bipartite graph joining $j$ to the elements of $\Th_k(Q_j)$ is: for every
set $J$ of indices, $|\bigcup_{j\in J}\Th_k(Q_j)|\ge|J|$. Given $J$, put
$S=\bigcup_{j\in J}\Th_k(Q_j)$; then $J\subseteq\{j:\Th_k(Q_j)\subseteq S\}$, so
\eqref{eq:cnp} gives $|J|\le|\{j:\Th_k(Q_j)\subseteq S\}|\le|S|$, and Hall's condition follows.
Conversely, if \eqref{eq:cnp} fails for some $S$, then the set $J=\{j:\Th_k(Q_j)\subseteq S\}$ has
$|J|>|S|$ while $\bigcup_{j\in J}\Th_k(Q_j)\subseteq S$, so Hall's condition fails too.
\end{proof}

\begin{remark}\label{rem:hall}
For $n=2$ the condition \eqref{eq:cnp} is therefore: at most two of the hypersurfaces pass through
$E_k$, and for each $i\ne k$ at most one of those passing through $E_k$ has
$\Th_k(Q_j)=\{i\}$. In general CNP, being a Hall condition, can be verified by a bipartite matching
algorithm, so it is an effective condition on the Newton polytopes.
\end{remark}

\section{The exact defect}\label{sec:exact}

For an arbitrary source the defect is still a ratio of mean values. With $\mathbf f$ a reduced
representation, put
\begin{equation}\label{eq:nonlinear}
\deff_f(V(Q))=1-\frac{\int_{S^{s-1}}\max_{I\in S(Q)}\langle I,\sigma(\theta)\rangle\,d\sigma}
{d\int_{S^{s-1}}\mu(\theta)\,d\sigma},
\end{equation}
where
\[
\sigma(\theta)=\bigl(h_{\New(f_0)}(\theta),\dots,h_{\New(f_n)}(\theta)\bigr),\qquad
\mu(\theta)=\max_i\sigma_i(\theta);
\]
this is Lemma \ref{lem:exactk}, whose proof uses nothing but the Jensen formula \eqref{eq:jensen},
exact in every dimension. In three cases it
becomes a ratio of mean widths, so that the extremal problem becomes a finite-dimensional linear
program: linear sources of any dimension (\S\ref{ss:meanwidth}), curves (\S\ref{sec:curve}), and
sources of rank one (\S\ref{ss:rankone}). For a curve the closed form gives in addition the bound $2/d$
for a single hypersurface, with no hypothesis on the position of the hypersurfaces (\S\ref{ss:single}).

\subsection{An arbitrary source}

\begin{lemma}\label{lem:exactk}
Let $f\colon\RR^s\to\TP^n$ be a tropical holomorphic map with reduced representation $\mathbf f$, and let
$V(Q)$ be a hypersurface of degree $d$. Then, uniformly in $\theta\in S^{s-1}$,
\[
f_i(r\theta)=r\,\sigma_i(\theta)+O(1),\qquad
Q(f)(r\theta)=r\max_{I\in S(Q)}\langle I,\sigma(\theta)\rangle+O(1),
\]
so that, with $u(\theta):=d\,\mu(\theta)-\max_{I\in S(Q)}\langle I,\sigma(\theta)\rangle\ge0$,
\[
m_f(r,V(Q))=\frac{r}{\omega_s}\int_{S^{s-1}}u(\theta)\,d\sigma(\theta)+O(1),\qquad
T_f(r)=\frac{r}{\omega_s}\int_{S^{s-1}}\mu(\theta)\,d\sigma(\theta)+O(1),
\]
and \eqref{eq:nonlinear} holds. In particular $T_f(r)\to\infty$ unless $f$ is constant.
\end{lemma}

\begin{proof}
Write $f_i=\max_j(\alpha_{ij}+\langle m_{ij},x\rangle)$ and $S(f_i)=\{m_{ij}\}$. Then
$f_i(r\theta)=\max_j(\alpha_{ij}+r\langle m_{ij},\theta\rangle)=r\,h_{\New(f_i)}(\theta)+O(1)$,
the error being uniform because the index set is finite and $S^{s-1}$ is compact. For the second
assertion, $Q(f)$ is the tropical polynomial with monomials $\sum_iI_im_{ij_i}$, $I\in S(Q)$; since $I_i\ge0$, the
maximum over the choices of $j_i$ factorizes, so its support function at $\theta$ is
$\max_{I\in S(Q)}\sum_iI_ih_{\New(f_i)}(\theta)=\max_{I\in S(Q)}\langle I,\sigma(\theta)\rangle$, again
with error $O(1)$ along the ray. The formula for $m_f$ follows from \eqref{eq:weil} and
\eqref{eq:Tf}, that for $N_f$ from \eqref{eq:jensen}, and \eqref{eq:nonlinear} from
\eqref{eq:fmt} and Remark \ref{rem:defect}; that for $T_f$ is \eqref{eq:Tf} together with the first
asymptotic. For the last assertion, $\mu$ is the support function of
$P:=\mathrm{conv}\bigcup_i\New(f_i)$, so $\frac1{\omega_s}\int_{S^{s-1}}\mu=w(P)$, where
$w(P):=\frac1{\omega_s}\int_{S^{s-1}}h_P(\theta)\,d\sigma(\theta)$ is the mean width; this is
translation invariant, so taking $0\in P$ we have $\mu\ge0$, and $\frac1{\omega_s}\int\mu=0$ forces
$\mu\equiv0$, that is, $P$ is a single point. Then all $\New(f_i)$ coincide with that point $\{m\}$, so that
$f_i=\langle m,x\rangle+c_i$ for every $i$ and $f$ is constant.
\end{proof}

\begin{remark}\label{rem:reducedk}
Formula \eqref{eq:nonlinear} is invariant under adding to all $f_i$ a common affine function
$\varphi=\langle v,x\rangle+c$: the Newton polytopes are translated by $v$, so $\sigma$ becomes
$\sigma+\langle v,\theta\rangle$ in every coordinate and the gaps are unchanged, while the two
integrals shift by $d\int\langle v,\theta\rangle=0$ and $\int\langle v,\theta\rangle=0$, the constant
$c$ cancelling between the mean and the value at the origin. A common tropical polynomial $P$ of
positive degree, on the other hand, is excluded by the hypothesis: at each point of its corner locus
$V(P)\ne\emptyset$ none of the sums $f_i+P$ is differentiable, so that the tuple would not be a
reduced representation. Thus $\mathbf f$ is required to be reduced, as in Definition \ref{def:trophol},
and the requirement pins the formula down: two reduced representations of the same map differ by an
affine function, and \eqref{eq:nonlinear} gives the same defect for both.
\end{remark}

\smallskip
\noindent\emph{The three closed-form conditions.} The conditions under which the defect is computed in
closed form are one and the same condition, written in the coordinates of each class. For a linear source $\frac1{\omega_s}\int\mu=w_U(\Delta)$, because $\mu$ is
the support function of $\Delta_U=\mathrm{conv}(U_0,\dots,U_n)$; for a curve
$\frac1{\omega_1}\int_{S^0}\mu=\frac12(A-B)$; for a map of exponential-sum type
$\frac1{\omega_{2m}}\int_{S^{2m-1}}\mu=w(P)$, with $P=\mathrm{conv}\bigcup_iP_i$. Hence each of $w_U(\Delta)>0$
(Theorem \ref{thm:formulaK}), $A>B$ (Corollary \ref{thm:formula}) and $w(P)>0$
(Theorem \ref{thm:expdefect} and \ref{thm:expmain}) says that $\int\mu\,d\sigma>0$ on the sphere of
the source; by Lemma \ref{lem:exactk} in the tropical category and Lemma \ref{lem:expslopes} for
exponential sums this is equivalent to $f$ being nonconstant. None of them is an extra hypothesis:
they are the normalisation in
which the class is written, and they are what makes $T_f(r)\to\infty$ and the defect defined.

\subsection{Linear sources}\label{ss:meanwidth}

In this subsection $F\colon\RR^s\to\TP^n$ is linear, $\mathbf F=Ux+b$ with $U$ an $(n+1)\times s$ matrix.
For a linear source the slope of $x^I\circ\mathbf F$ in the direction $\theta\in S^{s-1}$ is
$\langle I,U\theta\rangle$, so \eqref{eq:jensen} gives the defect as a ratio of mean widths.

\begin{theorem}[Exact defect]\label{thm:formulaK}
Let $F\colon\RR^s\to\TP^n$ be linear, $\mathbf F=Ux+b$, let $Q$ be a tropical polynomial of degree
$d$, and put
\[
w_U(P):=\frac1{\omega_s}\int_{S^{s-1}}\max_{I\in P}\langle I,U\theta\rangle\,d\sigma(\theta),
\qquad \Delta=\mathrm{conv}(e_0,\dots,e_n).
\]
If $w_U(\Delta)>0$, then
\begin{equation}\label{eq:meanwidth}
\deff_F(V(Q))\ =\ 1-\frac{w_U(\New(Q))}{d\,w_U(\Delta)} .
\end{equation}
\end{theorem}

\begin{proof}
Since $\mathbf F(r\theta)=r\,U\theta+O(1)$ and $|I|=d$, one has
$\|\mathbf F(r\theta)\|=r\max_i\langle U_i,\theta\rangle+O(1)$ and
$Q(F)(r\theta)=r\max_I\langle I,U\theta\rangle+O(1)$; hence
\[
T_F(r)=r\,w_U(\Delta)+O(1),\qquad N_F(r,V(Q))=r\,w_U(\New(Q))+O(1),
\]
the second by \eqref{eq:jensen}, whose right-hand side is the mean of $Q(F)(r\theta)$ minus $Q(F)(0)$.
Dividing gives the claim.
\end{proof}

The quantity $w_U(P)$ is the mean width of $P$ in the directions cut out by $U$; by
Lemma \ref{lem:meanwidth} it is Minkowski additive and homogeneous of degree one, so that
\eqref{eq:meanwidth} is a Minkowski-linear functional of $\New(Q)$. For fixed $U$ the extremal
problem is
therefore a finite-dimensional linear program, with the dual certificate of
Remark \ref{rem:certificate}, and $\New(Q)\subseteq d\Delta$ gives $\deff_F\ge0$.

\subsection{Curves}\label{sec:curve}

In this subsection $s=1$, and $f\colon\RR\to\TP^n$ is a tropical holomorphic curve with reduced
representation $f_i(x)=\max_j(a_{ij}+m_{ij}x)$. By \S\ref{ss:prelimnevan2} only the two vectors of
asymptotic slopes enter, $a_i=\max_jm_{ij}$ and $b_i=\min_jm_{ij}$; in the affine case $a=b=u$ and
$\mathbf f(x)=ux+b$, normalized by $\min_iu_i=0$. By \eqref{eq:jensen} the counting function of a
tropical entire function $u$ on $\RR$ is exact:
$N(r,1_\TT\oslash u)=\frac12\bigl(u(r)+u(-r)\bigr)-u(0)$. What is specific to a curve is the closed
form \eqref{eq:curvedefect} of the defect, in which the slope vector takes only the two values $a$ and
$-b$; the bound itself is the case $s=1$ of Theorem \ref{thm:anyk} (\S\ref{ss:anyk}).

Only the asymptotics of the order and counting functions are used. With $A=\max_ia_i$,
$B=\min_ib_i$, $h_S(a):=\max_{I\in S}I\cdot a$ and $m_S(b):=\min_{I\in S}I\cdot b$,
\begin{equation}\label{eq:asymptotics}
T_f(r)=\tfrac12(A-B)\,r+O(1),\qquad
N_f(r,V(Q))=\tfrac12\bigl(h_{S(Q)}(a)-m_{S(Q)}(b)\bigr)r+O(1).
\end{equation}
The first holds because $f_i(r)=a_ir+O(1)$ and $f_i(-r)=-b_ir+O(1)$, so that
$\|\mathbf f(r)\|=\max_if_i(r)=Ar+O(1)$ and $\|\mathbf f(-r)\|=-Br+O(1)$, and the mean over
$S^0=\{\pm1\}$ is $\frac12(A-B)r+O(1)$; the second is \eqref{eq:jensen} applied to the tropical
entire function $Q(f)$, whose values at $r$ and at $-r$ are $(\max_II\cdot a)r+O(1)$ and
$(-\min_II\cdot b)r+O(1)$ respectively. Both identities are exact up to the stated $O(1)$, so no
genericity is required: coincident slopes introduce no error.

\begin{corollary}[Exact defect for a curve]\label{thm:formula}
Let $f\colon\RR\to\TP^n$ be a tropical holomorphic curve with $A>B$, and let $Q$ be a tropical
polynomial of degree $d$. Then
\begin{equation}\label{eq:curvedefect}
\deff_f(V(Q))=1-\frac{h_{S(Q)}(a)-m_{S(Q)}(b)}{d\,(A-B)} .
\end{equation}
\end{corollary}

\begin{proof}
The defect is $1-\lim N_f(r,V(Q))/(d\,T_f(r))$, and by \eqref{eq:asymptotics} both functions are
linear in $r$ with the stated slopes; since $A>B$ there is $c>0$ with $T_f(r)\ge c\,r$ for large
$r$, whence
\[
\frac{N_f(r,V(Q))}{d\,T_f(r)}
=\frac{h_{S(Q)}(a)-m_{S(Q)}(b)}{d(A-B)}+O(r^{-1}),
\]
and the definition of the defect gives \eqref{eq:curvedefect}. For affine $f$ this is
Theorem~\ref{thm:formulaK} at $s=1$, where $w_u(P)=\frac12\spn_u(P)$ and
$w_u(\Delta)=\frac12\spread(u)$.
\end{proof}

\begin{remark}[The affine case: the Newton formula]\label{rem:newton}
When $f$ is affine, $a=b=u$ and $A-B=\spread(u)$, while $h_S(u)-m_S(u)=\spn_u(S)$; then
\eqref{eq:curvedefect} reads
\[
\deff_f(V(Q))=1-\frac{\spn_u(Q)}{d\,\spread(u)} ,
\]
the Newton formula for a curve of direction $u$, that is, the case $s=1$ of \eqref{eq:meanwidth}
with $w_u(P)=\frac12\spn_u(P)$. Its direct computation, which is also the only analytic input of the
paper, is the case $a=b=u$ of the proof above: after the normalisation $\min_iu_i=0$ one has
$\|\mathbf f(r)\|=\spread(u)r+O(1)$ and $\|\mathbf f(-r)\|=O(1)$, so the mean over $S^0$ is
$\frac12\spread(u)r+O(1)$, while $Q(f)(\pm r)$ equals $(\max_II\cdot u)r+O(1)$ and
$(\min_II\cdot u)r+O(1)$.
\end{remark}

\begin{remark}\label{rem:duality}
The affine case of Corollary \ref{thm:formula}, Remark \ref{rem:newton}, is the exact tropical
analogue of the classical defect formula for exponential curves: for $f=[e^{a_0z}:\cdots:e^{a_nz}]$ with $0=a_0<\cdots<a_n$ rationally
independent and $D=\{Q=0\}$ one has $\deff_f(D)=1-(M-m)/(da_n)$ with $M,m$ the maximum and the
minimum of $I\cdot a$ over $S(Q)$. The two formulas are the same expression with $u$ in place of
$a$; tropically the direction is discrete, which turns the extremal problem into a combinatorial
one.
\end{remark}

\begin{remark}\label{rem:coeff}
By Corollary \ref{thm:formula} the defect depends only on $S(Q)$ and on the two end vectors
$a,b$. Hence any hypothesis
constraining only the coefficients of $Q$ is invisible to the defect sum. This is why the
hypotheses of Theorem \ref{thm:anyk} are conditions on supports, and why the transversality part
of normal crossings has to be replaced by its combinatorial counterpart, CNP.
\end{remark}

\subsection{The bound for one hypersurface}\label{ss:single}

\begin{theorem}[One hypersurface]\label{thm:single}
Let $f\colon\RR\to\TP^n$ be a tropical holomorphic curve with $A>B$, and let $V(Q)$ be regular of degree $d$. Then $\deff_f(V(Q))\le2/d$.
\end{theorem}

\begin{proof}
Let $A=\max_ia_i$ and $B=\min_ib_i$, choose $\kappa,\kappa'$ with $a_\kappa=A$ and $b_{\kappa'}=B$, and
put $u':=dA-h_S(a)$, $v:=m_S(b)-dB$, so that $\deff_f(V(Q))=(u'+v)/(d(A-B))$ by \eqref{eq:curvedefect}.
If $d\,e_\kappa\in S(Q)$ then $h_S(a)\ge dA$ and $u'\le0$. Otherwise $E_\kappa\in V(Q)$ by
Lemma~\ref{lem:EkinV}, and (R2) gives $\max_II_\kappa=d-1$; then $\Th_\kappa(Q)\ne\emptyset$, and for every $i\in\Th_\kappa(Q)$ the
monomial $e_i+(d-1)e_\kappa$ belongs to $S(Q)$, whence
$h_S(a)\ge(d-1)A+a_i\ge(d-1)A+B$ and $u'\le A-B$. Symmetrically $v\le A-B$: if
$d\,e_{\kappa'}\in S(Q)$ then $m_S(b)\le dB$ and $v\le0$, otherwise $E_{\kappa'}\in V(Q)$ by
Lemma~\ref{lem:EkinV}, and (R2) gives
$\max_II_{\kappa'}=d-1$, and for $j\in\Th_{\kappa'}(Q)$ the monomial $e_j+(d-1)e_{\kappa'}$ gives
$m_S(b)\le(d-1)B+b_j\le(d-1)B+A$. Hence
\[
h_S(a)-m_S(b)=d(A-B)-(u'+v)\ \ge\ (d-2)(A-B),
\]
and \eqref{eq:curvedefect} gives $\deff_f(V(Q))\le1-(d-2)/d=2/d$.
\end{proof}

\begin{remark}\label{rem:single}
The proof uses (R2), and only at the two indices $\kappa,\kappa'$ at which $a$ and $b$ are extremal:
neither (R1) nor (R3) enters the estimate, and this is the analogue of the classical fact that
smoothness enters only through the tangent hyperplanes at the end points of the direction of $f$. The
hypothesis is stated as regularity rather than as (R2) alone because the objects of the theorem are the
divisors $V(Q)$: only (R1) makes the tangent data $\Th_k$ a function of $V(Q)$ (\S\ref{ss:regular}).
For $d\le2$ the bound $2/d\ge1$ says nothing beyond $\deff\le1$; for $d\ge3$ it is attained for every
$d$ when $n=1$ (Theorem \ref{thm:n1}).
\end{remark}

\subsection{Sources of rank one}\label{ss:rankone}

The count of \S\ref{sec:anyk} uses only that the slope vector takes two values, at $\pm1$. A
source of dimension $s\ge2$ can share this property. Let $G\colon\RR\to\TP^n$ be a tropical holomorphic
curve and $L\colon\RR^s\to\RR$ a nonzero linear functional, and consider $F:=G\circ L$, i.e.
$F_i(x)=G_i(Lx)$. Then $F$ is a tropical holomorphic map of dimension $s$, not affine in general, and
its components have Newton polytopes which are segments, namely the images of the $\New(G_i)$ under
multiplication by $L$: precisely,
$\sigma_{F,i}(\theta)=h_{\New(G_i)}(L\theta)$, so that $\sigma_F$ takes only the two values
$\sigma_G(1)=a$ and $\sigma_G(-1)=-b$.

\begin{theorem}\label{thm:rankone}
Let $G\colon\RR\to\TP^n$ be a tropical holomorphic curve with $A>B$, let $L\colon\RR^s\to\RR$ be
linear and nonzero, and put $F=G\circ L$. Then, for every tropical polynomial $Q$ of degree $d$,
\[
\deff_F(V(Q))=\deff_G(V(Q)).
\]
\end{theorem}

\begin{proof}
For $L\theta\ne0$ put $\bar\theta:=L\theta/|L\theta|\in\{\pm1\}$. By homogeneity
$\sigma_F(\theta)=h_{\New(G_i)}(L\theta)=|L\theta|\,\sigma_G(\bar\theta)$, hence
\[
\max_{I\in\New(Q)}\langle I,\sigma_F(\theta)\rangle
=|L\theta|\max_{I\in\New(Q)}\langle I,\sigma_G(\bar\theta)\rangle,\qquad
\max_i\sigma_{F,i}(\theta)=|L\theta|\max_i\sigma_{G,i}(\bar\theta),
\]
with the same factor $|L\theta|$ in the two integrands. Write $h(\bar\theta)$ and $\mu_G(\bar\theta)$ for
the two right-hand sides. The two hemispheres $L\theta\gtrless0$ carry the
same weighted measure, by $\theta\mapsto-\theta$ and $|L(-\theta)|=|L\theta|$, and on them
$\bar\theta$ equals $1$, respectively $-1$; hence the quotient of
$\int_{S^{s-1}}|L\theta|\,h(\bar\theta)\,d\sigma$ by
$\int_{S^{s-1}}|L\theta|\,\mu_G(\bar\theta)\,d\sigma$ is
$\bigl(h(1)+h(-1)\bigr)\big/\bigl(\mu_G(1)+\mu_G(-1)\bigr)=\bigl(h_S(a)-m_S(b)\bigr)/(A-B)$,
which by \eqref{eq:curvedefect} equals $d\bigl(1-\deff_G(V(Q))\bigr)$. Since \eqref{eq:nonlinear}
expresses $\deff_F(V(Q))$ as $1-\frac1d$ times this quotient, $\deff_F(V(Q))=\deff_G(V(Q))$.
\end{proof}

Thus the defect of a source whose components have Newton polytopes which are parallel segments is
that of a curve, in any dimension, and by Corollary \ref{cor:curve} such a source satisfies the bound
$(n+1)/d$ whenever the divisors are regular of degree $d$ in combinatorial normal position: this is
the class in which the slope vector still takes only the two values of a curve, and it is the case of
Theorem \ref{thm:anyk} in which the defect reduces to that of $G$. The general source, for which $\sigma$ is a genuine support function
$\theta\mapsto h_{\New(F_i)}(\theta)$, is treated in \S\ref{sec:anyk}.

\section{The defect relation}\label{sec:anyk}

This section proves the bound for an arbitrary source. Two lemmas are needed, both pointwise in
$\theta$: the Hall count of \S\ref{ss:hallk}, which bounds
$\sum_j\bigl(d\mu(\theta)-\max_I\langle I,\sigma(\theta)\rangle\bigr)$ by the gaps of
$\sigma(\theta)$ at a fixed direction, and the identity of \S\ref{ss:gap}, which pairs the gaps of
$\sigma(\theta)$ with those of $\sigma(-\theta)$ and turns the two counts into one. The theorem then
follows by integrating in $\theta$ (\S\ref{ss:anyk}), and \S\ref{ss:consequences} recovers the
closed-form cases of \S\ref{sec:exact} as corollaries; \S\ref{ss:remarksproof} collects the remarks on
the proof.

\subsection{The pointwise Hall count}\label{ss:hallk}

For a vector $v\in\RR^{n+1}$ let $v_{(0)}\le\cdots\le v_{(n)}$ be its coordinates in increasing order
and $g_\ell(v)=v_{(\ell)}-v_{(\ell-1)}$, $1\le\ell\le n$, the gaps.

\begin{lemma}\label{lem:hallk}
Let $f\colon\RR^s\to\TP^n$ be a tropical holomorphic map with reduced representation, with
characteristic vector $\sigma$ and maximum $\mu$, and assume $V(Q_1),\dots,V(Q_q)$ regular of degree
$d$ and in combinatorial normal position. Then, for every $\theta\in S^{s-1}$,
\begin{equation}\label{eq:pointwise}
\sum_{j=1}^{q}\Bigl(d\,\mu(\theta)-\max_{I\in S(Q_j)}\langle I,\sigma(\theta)\rangle\Bigr)
\ \le\ \sum_{\ell=1}^{n}\ell\,g_\ell\bigl(\sigma(\theta)\bigr).
\end{equation}
\end{lemma}

\begin{proof}
Fix $\theta$, write $u_j$ for the $j$-th summand of \eqref{eq:pointwise}, and order the coordinates of
$\sigma=\sigma(\theta)$ increasingly, ties broken arbitrarily;
let $\rank(i)$ be the position of $i$, and let $\kappa$ be an index at which $\sigma$ is maximal, chosen
with maximal rank, so that $\sigma_\kappa=\mu(\theta)$. If $E_\kappa\notin V(Q_j)$, that is
$d\,e_\kappa\in S(Q_j)$ by Lemma~\ref{lem:EkinV}, then $\max_I\langle I,\sigma\rangle\ge d\,\sigma_\kappa=d\mu$ and the $j$-th
term is $\le0$; such $j$ are discarded. For the remaining $j$ one has $d\,e_\kappa\notin S(Q_j)$ --- at
$E_\kappa$ only the monomial $x_\kappa^d$ can be maximal --- hence $\max_II_\kappa\le d-1$ by
Lemma~\ref{lem:EkinV}, while
regularity at $E_\kappa$ gives $\max_II_\kappa\ge d-1$; therefore $\max_II_\kappa=d-1$,
$\Th_\kappa(Q_j)\ne\emptyset$ (for $d=1$ this reads: $e_\kappa\notin S(Q_j)$ and $|S(Q_j)|\ge2$, so
$e_i\in S(Q_j)$ for some $i\ne\kappa$, and $e_i=e_i+0\cdot e_\kappa$), and for
$i\in\Th_\kappa(Q_j)$ the monomial $e_i+(d-1)e_\kappa$ belongs to
$S(Q_j)$. Hence
\[
\max_{I}\langle I,\sigma\rangle\ \ge\ (d-1)\mu+\sigma_i,\qquad\text{i.e.}\qquad
u_j\ \le\ \mu-\sigma_i .
\]
Let $\rho_j=\max\{\rank(i):i\in\Th_\kappa(Q_j)\}$. Since $\mu-\sigma_i=\sum_{\ell>\rank(i)}g_\ell$, we get
$u_j\le\sum_{\ell>\rho_j}g_\ell$, and $\rho_j<\ell$ means $\Th_\kappa(Q_j)\subseteq\{i:\rank(i)<\ell\}$, a set of $\ell$
elements. By CNP at $\kappa$, at most $\ell$ of the $j$ satisfy this; summing over $\ell$,
\[
\sum_j u_j\ \le\ \sum_{\ell=1}^{n}g_\ell\cdot\#\{j:E_\kappa\in V(Q_j),\ \rho_j<\ell\}\ \le\ \sum_{\ell=1}^{n}\ell\,g_\ell,
\]
the discarded $j$ contributing at most $0$.
\end{proof}

\subsection{The gap identity}\label{ss:gap}

\begin{lemma}\label{lem:gap}
For every $v\in\RR^{n+1}$,
\begin{equation}\label{eq:identity}
\sum_{\ell=1}^{n}\ell\,g_\ell(v)=(n+1)\max_iv_i-\sum_{i=0}^{n}v_i .
\end{equation}
Consequently, if $\sigma$ is the characteristic vector of a reduced representation $\mathbf f$, then
for every $\theta$,
\begin{equation}\label{eq:pair}
\begin{aligned}
&\sum_{\ell=1}^{n}\ell\,g_\ell\bigl(\sigma(\theta)\bigr)+\sum_{\ell=1}^{n}\ell\,g_\ell\bigl(\sigma(-\theta)\bigr)\\
&\qquad=(n+1)\bigl(\mu(\theta)+\mu(-\theta)\bigr)
-\sum_{i=0}^{n}\bigl(h_{\New(f_i)}(\theta)+h_{\New(f_i)}(-\theta)\bigr)
\ \le\ (n+1)\bigl(\mu(\theta)+\mu(-\theta)\bigr).
\end{aligned}
\end{equation}
\end{lemma}

\begin{proof}
The identity follows by summation by parts,
\[
\sum_{\ell=1}^{n}\ell\bigl(v_{(\ell)}-v_{(\ell-1)}\bigr)
=n\,v_{(n)}-\sum_{\ell=0}^{n-1}v_{(\ell)}=(n+1)v_{(n)}-\sum_{i=0}^{n}v_i ,
\]
the middle step by collecting the coefficient of $v_{(\ell)}$, which is $\ell-(\ell+1)=-1$ for $\ell<n$. For
\eqref{eq:pair}, apply \eqref{eq:identity} to $\sigma(\theta)$ and to $\sigma(-\theta)$ and add: the
maxima are $\mu(\theta)$ and $\mu(-\theta)$, and $\sigma_i(\theta)+\sigma_i(-\theta)$ is the width of
$\New(f_i)$ in the direction $\theta$, which is nonnegative because
$h_M(\theta)+h_M(-\theta)=h_M(\theta)-m_M(\theta)$.
\end{proof}

\subsection{The bound for an arbitrary source}\label{ss:anyk}

Nothing will be assumed on the source dimension $s$, on the rank of $f$, or on the Newton polytopes
$\New(f_i)$: regularity and combinatorial normal position, the tropical forms of smoothness and normal
crossings, are the only hypotheses. The map is assumed nonconstant, which by Lemma \ref{lem:exactk} is
exactly what makes $T_f(r)\to\infty$ and the defect defined.

\begin{theorem}\label{thm:anyk}
Let $s\ge1$, let $f\colon\RR^s\to\TP^n$ be a nonconstant tropical holomorphic map with reduced
representation $\mathbf f$, and let $V(Q_1),\dots,V(Q_q)$ be regular of degree $d$ in combinatorial
normal position. Then, for every $r$,
\begin{equation}\label{eq:anyksmt}
\sum_{j=1}^{q}m_f(r,V(Q_j))\ \le\ (n+1)\,T_f(r)+O(1),
\end{equation}
and consequently
\begin{equation}\label{eq:anykdefect}
\sum_{j=1}^{q}\deff_f(V(Q_j))\ \le\ \frac{n+1}{d}.
\end{equation}
\end{theorem}

\begin{proof}
For $j=1,\dots,q$ put
\[
u_j(\theta):=d\,\mu(\theta)-\max_{I\in S(Q_j)}\langle I,\sigma(\theta)\rangle,
\]
the $j$-th summand of \eqref{eq:pointwise}, i.e.\ the function $u$ of Lemma \ref{lem:exactk} taken for
$Q=Q_j$; by that lemma, $m_f(r,V(Q_j))=\frac{r}{\omega_s}\int_{S^{s-1}}u_j\,d\sigma+O(1)$. By Lemma \ref{lem:hallk} (applied to these $u_j$),
\[
\sum_{j=1}^qm_f(r,V(Q_j))=\frac{r}{\omega_s}\int_{S^{s-1}}\sum_{j=1}^qu_j(\theta)\,d\sigma+O(1)
\le\frac{r}{\omega_s}\int_{S^{s-1}}\sum_{\ell=1}^{n}\ell\,g_\ell\bigl(\sigma(\theta)\bigr)d\sigma+O(1).
\]
Integrating \eqref{eq:pair} over the sphere and using $\int\mu(-\theta)d\sigma=\int\mu(\theta)d\sigma$,
\[
\frac{2}{\omega_s}\int_{S^{s-1}}\sum_{\ell=1}^{n}\ell\,g_\ell\bigl(\sigma(\theta)\bigr)d\sigma\ \le\ \frac{2(n+1)}{\omega_s}\int_{S^{s-1}}\mu(\theta)\,d\sigma,
\]
that is $\frac{1}{\omega_s}\int\sum_{\ell=1}^{n}\ell\,g_\ell\,d\sigma\le\frac{n+1}{\omega_s}\int\mu\,d\sigma$. Hence
$\sum_jm_f(r,V(Q_j))\le(n+1)\frac{r}{\omega_s}\int\mu+O(1)=(n+1)T_f(r)+O(1)$, which is \eqref{eq:anyksmt}.

For \eqref{eq:anykdefect} --- which is meaningful, $f$ being nonconstant and $T_f(r)\to\infty$ by
Lemma \ref{lem:exactk} --- write $T=T_f(r)$ and $N_j=N_f(r,V(Q_j))$. Since
$m_f(r,V(Q_j))=dT-N_j+O(1)$, the inequality \eqref{eq:anyksmt} gives
$\sum_jN_j\ge qdT-(n+1)T+O(1)$, that is $\sum_jN_j/(dT)\ge q-(n+1)/d+O(1/T)$. Hence
\[
\sum_j\deff_f(V(Q_j))=q-\sum_j\limsup_{r\to\infty}\frac{N_j}{dT}
\le q-\limsup_{r\to\infty}\sum_j\frac{N_j}{dT}\le\frac{n+1}{d},
\]
because the limsup of a sum is at most the sum of the limsups.
\end{proof}

\subsection{The cases of closed form}\label{ss:consequences}

For a linear source $\sigma(\theta)=U\theta$, \eqref{eq:nonlinear} becomes \eqref{eq:meanwidth}; for a
curve $\sigma$ takes only the two values $a$ and $-b$, and \eqref{eq:nonlinear} is
\eqref{eq:curvedefect}. In both cases Theorem \ref{thm:anyk} reads as follows.

\begin{corollary}[linear sources]\label{cor:linear}
Let $s\ge1$, let $F\colon\RR^s\to\TP^n$ be linear, $\mathbf F=Ux+b$, with $w_U(\Delta)>0$, and let
$V(Q_1),\dots,V(Q_q)$ be regular of degree $d$ in combinatorial normal position. Then
\[
\sum_{j=1}^{q}\deff_F(V(Q_j))\ \le\ \frac{n+1}{d},
\qquad\text{equivalently}\qquad
\sum_{j=1}^{q}m_F(r,V(Q_j))\ \le\ (n+1)\,T_F(r)+O(1).
\]
\end{corollary}

\begin{proof}
The components of $\mathbf F$ are differentiable everywhere, so $\mathbf F$ is a reduced
representation; and $w_U(\Delta)>0$ is $\int\mu>0$, so $F$ is nonconstant. Theorem \ref{thm:anyk}
applies.
\end{proof}

\begin{corollary}[curves]\label{cor:curve}
Let $f\colon\RR\to\TP^n$ be a tropical holomorphic curve with reduced representation and $A>B$, and
let $V(Q_1),\dots,V(Q_q)$ be regular of degree $d$ in combinatorial normal position. Then
$\sum_{j=1}^{q}\deff_f(V(Q_j))\le(n+1)/d$, equivalently
$\sum_{j=1}^{q}m_f(r,V(Q_j))\le(n+1)\,T_f(r)+O(1)$.
\end{corollary}

\begin{proof}
Theorem \ref{thm:anyk} with $s=1$; the hypothesis $A>B$ makes $f$ nonconstant.
\end{proof}

The proximity form of the second main theorem is therefore not a separate statement: for a curve and
a single regular hypersurface, Theorem \ref{thm:single} and the first main theorem give
$m_f(r,V(Q))\le2\,T_f(r)+O(1)$.

\subsection{Remarks on the proof}\label{ss:remarksproof}

\begin{remark}[one inequality in two forms]\label{rem:twoforms}
The bound on the defect and the bound on the proximity function are the same statement: by \eqref{eq:fmt} and the asymptotic
linearity of Lemma \ref{lem:exactk}, $m_f(r,V(Q_j))/(d\,T_f(r))\to\deff_f(V(Q_j))$, so dividing \eqref{eq:anyksmt} by
$d\,T_f(r)$ and letting $r\to\infty$ recovers \eqref{eq:anykdefect}, and conversely the defect bound
integrates back, $T_f$ being asymptotically linear in $r$. Two differences with the classical
statement are worth recording. The error is $O(1)$ and not $O(\log(rT_f(r)))$: tropically $T_f$ and
$N_f$ are piecewise linear in $r$, so the second main theorem is exact up to a bounded term. And there
is no ramification term: classically the constant $n+1$ comes from $N_W$, and the defect relation is
what is left after dropping it, whereas here the constant comes from the Hall condition alone. The
number $n+1$ has the same meaning in the two categories: it is the number of coordinate directions,
counted classically by the Wronskian and here by the Hall condition \eqref{eq:cnp}.
\end{remark}

\begin{remark}\label{rem:certificate}
For a linear source \eqref{eq:pair} is an equality, so that the two bounds used in
Lemma \ref{lem:hallk} are optimal for the count. That count is a duality argument with an explicit
certificate: the $2n$ constraints of CNP indexed
by $\bigl(\kappa,\{i:\operatorname{rank}_a(i)<k\}\bigr)$ and $\bigl(\kappa',\{i:\operatorname{rank}_b(i)\ge k\}\bigr)$,
$1\le k\le n$, are used with weights $g_k=g_k(\sigma(\theta))$ and $g'_k=g_k(-\sigma(-\theta))$,
and the weighted sum is
$\sum_{k=1}^{n}\bigl(kg_k+(n+1-k)g'_k\bigr)$, which equals $(n+1)\spread(u)$ in the affine case $a=b=u$
by \eqref{eq:pair}; nothing is lost. This is the exact tropical counterpart
of the classical certificate, and it explains why the same constant appears in the two
categories although one of them has no curvature.
\end{remark}

\begin{remark}[which of (R1)--(R3) is used]\label{rem:hyp}
Of the three conditions of Definition \ref{def:regular} only (R2) enters the estimates, and for each
direction it enters at one coordinate point only. In Lemma \ref{lem:hallk} that point is
$\kappa(\theta)$, where $\sigma(\theta)$ is maximal: either $d\,e_\kappa\in S(Q_j)$, whence the $j$-th
term of \eqref{eq:pointwise} is $\le0$, or $E_\kappa\in V(Q_j)$ (Lemma~\ref{lem:EkinV}), and then (R2) gives
$\max_II_\kappa=d-1$, hence a monomial $x_ix_\kappa^{d-1}$ and the bound $u_j\le\mu-\sigma_i$. The
identity of Lemma \ref{lem:gap} is then applied at $\theta$ and at $-\theta$, so that two points are
used in all; for a curve (Corollary \ref{cor:curve}) they are $\kappa$, where $a$ is maximal, and
$\kappa'$, where $b$ is minimal; for $n=1$ (\S\ref{sec:n1}) they are the two boundary points.

The other two conditions are therefore not used by any proof, and they are kept in the statements for
a reason of substance rather than of bookkeeping: the theorems are about the divisors $V(Q_j)$ and
their tangent data, and by \S\ref{ss:regular} it is (R1) that makes $\Th_k(Q)$, capacity and CNP
functions of $V(Q)$ and not of the polynomial representing it. (R3) enters no proof either; it belongs
to the notion of a smooth tropical hypersurface and is what allows Corollary \ref{cor:nc} to be read as
``smooth and normal crossings''. Where the argument itself is at stake --- the pointwise count of
\S\ref{ss:hallk} and the gap identity of Remark \ref{rem:certificate} --- nothing beyond (R2) at
those two points is needed.
\end{remark}

\begin{remark}\label{rem:k1}
For $s=1$ the sphere is $S^0=\{\pm1\}$ and, in the affine case, $\sigma(\pm1)=\pm u$, so the mean over
$S^0$ is the arithmetic mean of the values at $\pm1$: the count of Lemma \ref{lem:hallk} is then carried
out at the two ends of the curve, which is the form in which it appears in Corollary \ref{cor:curve}.
This is why capacity, a condition on the divisors alone, can carry a constant which is independent
of the source.
\end{remark}

\begin{remark}[equality]\label{rem:equalanys}
The inequality \eqref{eq:pair} is strict on a set of positive measure as soon as some $\New(f_i)$ is not
a single point, since then $\sum_i(h_{\New(f_i)}(\theta)+h_{\New(f_i)}(-\theta))>0$. Hence for a source
which is not linear the bound \eqref{eq:anykdefect} is strict, while the constant is still sharp: affine
sources attain it (Examples \ref{ex:eq} and \ref{ex:eq4}). In other words, nonlinearity lowers the defect, and the amount by which it does so is the mean, over
directions, of the widths of the Newton polytopes.
\end{remark}

\begin{remark}[capacity remains indispensable]\label{rem:capacity}
Theorem \ref{thm:anyk} does not make capacity redundant. For $s=n=2$, $d=3$,
$\mathbf F(x)=(3x_0,\,8x_1,\,2x_0+4x_1)$ and regular supports
\[
S_1=\{(0,0,3),(1,1,1),(1,2,0),(2,1,0)\},\qquad
S_2=\{(0,1,2),(1,0,2),(1,1,1),(1,2,0),(2,1,0)\},
\]
a numerical evaluation of \eqref{eq:meanwidth} gives
$\sum_j\deff_F(V(Q_j))=1.2876\ldots>1=(n+1)/d$, the pair failing capacity at $E_0$ with $\Th_0=\{1\}$
for both, the mirror image of the failure in Proposition \ref{prop:proviso} (there at $E_1$ with
$\Th_1=\{0\}$). The constant of Theorem \ref{thm:anyk} is therefore
determined by the Hall condition, and not by the dimension of the source.
\end{remark}

\begin{remark}[distinct degrees]\label{rem:degrees}
Nothing in the proof uses that the degrees coincide. If $V(Q_j)$ has degree $d_j$, the monomial
$e_i+(d_j-1)e_\kappa$ still has degree $d_j$, so that the pointwise estimate reads
$u_j\le\mu-\sigma_i$ with $u_j:=d_j\mu-\max_{I\in S(Q_j)}\langle I,\sigma\rangle$, exactly as before.
The count of Lemma \ref{lem:hallk} enters only through (R2) at $E_\kappa$, and there with the degree
$d_j$ of $Q_j$; the identity of Lemma \ref{lem:gap} and the definition \eqref{eq:cnp} of combinatorial
normal position do not involve the degree at all. Since
$\deff_f(V(Q_j))=\int u_j\big/\bigl(d_j\int\mu\bigr)$, one obtains
\[
\sum_{j=1}^{q}\deff_f(V(Q_j))\ \le\ \frac{n+1}{\min_jd_j},
\]
which for a common degree $d$ is \eqref{eq:anykdefect}. The same computation applies in the classical
category, where it gives $(n+1)/\min_jd_j$ in place of \eqref{eq:expgriffiths}; the case of distinct
degrees is therefore covered by both theorems, the constant being read off from the smallest degree.
\end{remark}

\section{Sharpness of the hypotheses}\label{sec:nc}

The capacity condition of Definition \ref{def:cnp} was meant to be the combinatorial counterpart of
normal crossings. In this section we make this precise. A cone condition at a coordinate point does
give the capacity inequalities, but only after one configuration is excluded --- that in which the
lowest order part of $Q$ at $E_k$ is a single monomial. So understood, the cone condition is strictly
stronger than the transversality of the corner loci: there are two regular cubics, transversal in the
torus and with distinct branches at the coordinate points, for which the bound $(n+1)/d$ fails. The examples themselves are collected in
\S\S\ref{ss:fail} and \ref{ss:attained}: in the first, one of the two hypotheses fails and the bound is
exceeded; in the second, the bound is attained.

\subsection{The tangent cone at a coordinate point}\label{ss:cone}

Fix $k$ and let $Q$ be of degree $d$ with $E_k\in V(Q)$, i.e.\ $\max_II_k\le d-1$ by
Lemma~\ref{lem:EkinV}. Normalize the
representatives by $v_k=0$ and measure the distance from the strata $\{v_i=-\infty\}$ by
$y_i:=-v_i\ge0$, so that $y_k=0$ and the strata $i\ne k$ sit at $y_i=+\infty$; a point of the torus
tending to $E_k$ then has $y_i=t\,a_i$ with $t\to+\infty$ and
$a\in\RR^{\{0,\dots,n\}\setminus\{k\}}_{\ge0}$, $a\ne0$. Since
$I\cdot v=-\sum_{i\ne k}I_i y_i=-t\sum_{i\ne k}I_ia_i$ and $|I|=d$, the monomial $x^I$ contributes
$a_I-t\sum_{i\ne k}I_ia_i$, so the monomials that survive at $E_k$ are those minimizing
$\sum_{i\ne k}I_ia_i$; and points of $\overline{V(Q)}$ approach $E_k$ along the direction $a$
exactly when that minimum is attained at two or more monomials. Accordingly we call
\[
\Si_k(Q):=\Bigl\{\,a\in\RR^{\{0,\dots,n\}\setminus\{k\}}_{\ge0}:\
\min_{I\in S(Q)}\sum_{i\ne k}I_ia_i\ \text{is attained at}\ \ge2\ \text{monomials}\,\Bigr\}\cup\{0\}
\]
the \emph{tangent cone of $V(Q)$ at $E_k$}. It depends on $S(Q)$ only, and it is a finite union of
polyhedral cones of dimension at most $n-1$. We use two facts about it. First, it contains the
tangent cone of $\overline{V(Q)}$ at $E_k$: along a sequence of points of $V(Q)$ tending to $E_k$,
a monomial can be maximal only if it is minimal for $\sum_{i\ne k}I_ia_i$, and maximality at two
monomials forces that minimum to be attained twice; thus the normal crossing condition below is
stronger than the geometric one. Second, $\Th_k(Q)=\{i\ne k:x_ix_k^{d-1}\in S(Q)\}$ is precisely the
set of $i$ for which the monomial $e_i+(d-1)e_k$ occurs, and that monomial contributes the value
$a_i$ to the linear form above. When $|\Th_k(Q)|=1$ the lowest order part of $Q$ at $E_k$ is a single
monomial and the cone is determined by the next terms of $Q$ (cf.\ Remark \ref{rem:cnpvsnc}).

\begin{definition}[normal crossing at $E_k$]\label{def:nc}
$V(Q_1),\dots,V(Q_q)$ are in \emph{normal crossing at $E_k$} if for every subset $J$ of
$\{j:E_k\in V(Q_j)\}$,
\[
\dim\Bigl(\bigcap_{j\in J}\Si_k(Q_j)\Bigr)\ \le\ n-|J| .
\]
\end{definition}

For $n=2$ it says in particular that no two divisors through $E_k$ share a tangent ray.

\subsection{Normal crossing implies capacity}

\begin{lemma}[containment]\label{lem:contain}
Let $E_k\in V(Q)$ and let $S\subseteq\{0,\dots,n\}\setminus\{k\}$ with $\Th_k(Q)\subseteq S$ and
$|\Th_k(Q)|\ge2$. Then
\[
\RR^{\{i\,:\,i\notin S\}}_{\ge0}\ \subseteq\ \Si_k(Q).
\]
\end{lemma}

\begin{proof}
Let $a\ge0$ vanish on $S$. For every $I\in S(Q)$ we have $\sum_{i\ne k}I_ia_i\ge0$, and the value
$0$ is attained by every monomial supported in $S\cup\{k\}$. For $i\in\Th_k(Q)\subseteq S$ the monomial
$e_i+(d-1)e_k$ belongs to $S(Q)$ and gives the value $a_i=0$. Since $|\Th_k(Q)|\ge2$ there are at
least two of them, so the minimum $0$ is attained twice and $a\in\Si_k(Q)$.
\end{proof}

\begin{theorem}\label{thm:nc}
Suppose that $|\Th_k(Q_j)|\ge2$ for every $j$ with $E_k\in V(Q_j)$, and that
$V(Q_1),\dots,V(Q_q)$ are in normal crossing at $E_k$. Then for every
$S\subseteq\{0,\dots,n\}\setminus\{k\}$,
\[
\#\{\,j:\ E_k\in V(Q_j)\ \text{and}\ \Th_k(Q_j)\subseteq S\,\}\ \le\ |S| .
\]
\end{theorem}

\begin{proof}
Fix $S$ and let $J$ be the set displayed. For $j\in J$, Lemma \ref{lem:contain} gives
$\RR^{\{i\notin S\}}_{\ge0}\subseteq\Si_k(Q_j)$, a cone of dimension $n-|S|$; hence
$\bigcap_{j\in J}\Si_k(Q_j)$ has dimension at least $n-|S|$. By Definition \ref{def:nc} it has
dimension at most $n-|J|$. So $|J|\le|S|$.
\end{proof}

\begin{corollary}\label{cor:nc}
Let $V(Q_1),\dots,V(Q_q)$ be regular of degree $d$, in normal crossing at every coordinate point,
and suppose that $|\Th_k(Q_j)|\ge2$ whenever $E_k\in V(Q_j)$. Then for every nonconstant tropical
holomorphic map $f\colon\RR^s\to\TP^n$ with reduced representation, of any source dimension $s$,
\[
\sum_{j=1}^{q}\deff_f(V(Q_j))\ \le\ \frac{n+1}{d}.
\]
\end{corollary}

\begin{proof}
Theorem \ref{thm:nc} provides the capacity inequalities \eqref{eq:cnp} at every coordinate point
$k$, and Theorem \ref{thm:anyk} then gives the bound.
\end{proof}

The argument of Theorem \ref{thm:nc} is a dimension count, the one which underlies the general
position argument of \cite{Cartan}: $|J|$ hyperplanes in general position in an $n$-dimensional space
meet in codimension $|J|$, and if all of them contain the coordinate subspace
$\{u_i=0,\ i\in S\}$, of codimension $|S|$, then $|J|\le|S|$. The tropical argument is the same
one, with the orthant face $\RR^{\{i\notin S\}}_{\ge0}$ in place of the coordinate subspace and
Lemma \ref{lem:contain} in place of ``$\Th_k(Q_j)\subseteq S$ if and only if $H_j\supseteq\{u_i=0,\
i\in S\}$''. That substitution is exactly where the hypothesis $|\Th_k|\ge2$ enters; for
$n=2$ it says that CNP at $E_k$ is automatic as soon as every divisor through $E_k$ has
$|\Th_k|=2$.

\subsection{The cone condition is stronger than transversality}\label{ss:sharpnc}

Lemma \ref{lem:contain} uses the hypothesis $|\Th_k(Q)|\ge2$ essentially: when $|\Th_k(Q)|=1$ the
lowest order part of $Q$ at $E_k$ is a single monomial, the cone $\Si_k(Q)$ is governed by the next
terms of $Q$, and the argument of Theorem \ref{thm:nc} does not apply. The example below shows how
much stronger the cone condition of Definition \ref{def:nc} is than the transversality of the corner
loci: the two curves are as transversal as the torus alone can tell --- their corner loci meet in
finitely many points of the torus, transversally, and the branches through the common coordinate
points have distinct tangent rays --- and yet the bound $(n+1)/d$ fails for them.

\begin{proposition}\label{prop:ncnotenough}
There are regular tropical curves $V(Q_1),V(Q_2)$ of degree $3$ in $\TP^2$ whose corner loci meet
only in finitely many points of the torus, transversally, and whose branches through $E_0$ and
through $E_2$ have distinct tangent rays; and there is a tropical curve $f$ with
\[
\deff_f(V(Q_1))+\deff_f(V(Q_2))=\frac{19}{15}\ >\ 1=\frac{n+1}{d}.
\]
\end{proposition}

\begin{proof}
Take $n=2$, $d=3$, $u=(0,2,5)$ and
\[
S_1=\{(0,3,0),(1,0,2),(1,1,1),(2,0,1)\},\qquad
S_2=\{(0,2,1),(1,0,2),(1,1,1),(1,2,0),(2,0,1)\},
\]
with generic coefficients. Both supports are saturated, both have $\max_II_k\ge2$ and
$\min_II_k=0$ for each $k$, so both divisors are regular.

\emph{Defects.} On $S_1$ the values of $I\cdot u$ are $6,10,7,5$, so $\spn_u(Q_1)=5$ and
$\deff_f(V(Q_1))=1-\frac{5}{15}=\frac23=\frac2d$: this divisor is extremal for a single divisor. On
$S_2$ the values are $9,10,7,4,5$, so $\spn_u(Q_2)=6$ and
$\deff_f(V(Q_2))=1-\frac{6}{15}=\frac35$. The sum is $\frac23+\frac35=\frac{19}{15}$, and all
slopes are distinct.

\emph{Transversality.} Both divisors pass through $E_0$ and $E_2$, and only the second passes
through $E_1$. At $E_0$ the lowest order part of each $Q_i$ is the single monomial $x_0^2x_2$, so the branch
there is governed by the next terms. In the chart $x_0=1$ the local equation of $Q_1$ has the four
monomials $x_2,\ x_1x_2,\ x_2^2,\ x_1^3$, and the lower edge of its Newton polygon joins $(0,1)$ to
$(3,0)$, so the branch leaves $E_0$ in the direction $a_1:a_2=1:3$; that of $Q_2$ has the monomials
$x_2,\ x_1x_2,\ x_2^2,\ x_1^2,\ x_1^2x_2$, whose lower edge joins $(0,1)$ to $(2,0)$, giving the
direction $1:2$. At $E_2$, in the coordinates $a_0,a_1$, the corresponding
directions are $3:1$ and $2:1$. They are distinct. For generic coefficients the two corner loci have no wall in common: a wall of $V(Q)$
is a line
\[
\bigl\{(v_i,v_j):(I_i-I'_i)v_i+(I_j-I'_j)v_j=c_{I'}-c_I\bigr\}
\]
in the chart $y_k=0$, one for each pair $I,I'$ of monomials. Two such lines are parallel only when
the difference vectors $I-I'$ and $J-J'$ are proportional; when they are, coincidence imposes one
further linear equation on the constants $c_{I'}-c_I$ and $c_{J'}-c_J$. Hence coincidence is either
impossible or a nongeneric condition on the coefficients, and for generic ones no wall of $V(Q_1)$
lies on a wall of $V(Q_2)$, in any of the three charts. Distinct lines that meet are not parallel, so
the intersection of the two corner loci in the torus is finite and transverse.

\emph{Capacity fails.} At $E_0$ the monomials with $I_0=2$ are, in both supports, the single
monomial $(2,0,1)$; hence $\Th_0(Q_1)=\Th_0(Q_2)=\{2\}$. Taking $S=\{2\}$, of cardinality one, gives
two divisors with $\Th_0\subseteq S$, so the capacity inequality fails. The same happens at $E_2$,
where $\Th_2(Q_1)=\Th_2(Q_2)=\{0\}$.

\emph{The cone condition fails.} At $E_0$ both cones contain the ray $a_2=0$. Indeed, for
$a=(1,0)$ the form $\sum_{i\ne0}I_ia_i$ equals $I_1$, whose minimum on either support is $0$ and is
attained at the monomials with $I_1=0$: these are $(1,0,2)$ and $(2,0,1)$ for $S_1$, and
$(1,0,2)$ and $(2,0,1)$ for $S_2$. So a whole ray lies in $\Si_0(Q_1)\cap\Si_0(Q_2)$, whose dimension
is $1>n-2=0$: Definition \ref{def:nc} fails at $E_0$ although the two branches there leave $E_0$ in
the distinct directions computed above. The same happens at $E_2$, where $a=(0,1)$ gives the form
$I_1$, whose minimum is again attained at $(1,0,2)$ and $(2,0,1)$ in both supports, so both cones
contain the ray $a_0=0$. Thus the pair is transversal in the torus, with branches leaving the
coordinate points in distinct directions, but it does not satisfy the cone condition: the cone sees,
besides the direction of the branch, the boundary direction in which the Newton polytopes degenerate.
\end{proof}

\begin{remark}[the classical reading]\label{rem:classical}
Through Remark \ref{rem:duality} the example has a classical counterpart. For
$f=[1:e^{2z}:e^{5z}]$ and two cubics $D_1,D_2\subset\PP^2$ with the supports $S_1,S_2$ above and
generic coefficients, the classical defects are again $2/3$ and $3/5$, so that
$\deff_f(D_1)+\deff_f(D_2)=19/15>1$. The two cubics are smooth, and the only coordinate points they
have in common are $E_0$ and $E_2$; but the monomials with $I_0=2$ are, in both supports, the single
monomial $x_0^2x_2$, so both curves have the tangent line $\{x_2=0\}$ at $E_0$, and, for the same
reason, the tangent line $\{x_0=0\}$ at $E_2$. They are therefore tangent to each other at these two
points, and $D_1+D_2$ is not of normal crossings. So the classical reading of the example is an
instance of ``smooth but not normal crossing'', not a counterexample to Griffiths' conjecture, whose
hypothesis requires normal crossings.
\end{remark}

Thus transversality of the corner loci does not give the cone condition, and so does not give the
bound. It remains to decide whether the cone condition itself suffices; the next subsection shows
that it does not, so that the extra hypothesis of Lemma \ref{lem:contain} cannot be dropped either.

\subsection{The extra hypothesis cannot be dropped}\label{ss:proviso}

The hypothesis $|\Th_k(Q)|\ge2$ of Lemma \ref{lem:contain} is essential: without
it the cone condition does not imply capacity, and the bound itself fails.

\begin{proposition}\label{prop:proviso}
There are regular tropical curves $V(Q_1),V(Q_2)$ of degree $4$ in $\TP^2$, in normal crossing at
every coordinate point, and a tropical curve $f$ with
\[
\deff_f(V(Q_1))+\deff_f(V(Q_2))=\frac9{10}\ >\ \frac34=\frac{n+1}{d}.
\]
\end{proposition}

\begin{proof}
Take $n=2$, $d=4$, $u=(0,5,3)$ and
\[
\begin{aligned}
S_1&=\{(0,1,3),(1,1,2),(1,2,1),(1,3,0),(2,1,1),(3,0,1)\},\\
S_2&=\{(0,0,4),(1,1,2),(1,2,1),(1,3,0),(2,1,1),(2,2,0),(3,1,0)\},
\end{aligned}
\]
with generic coefficients. In the coordinates $(I_1,I_2)$ the Newton polytopes have the vertices
$(0,1),(3,0),(1,3)$ and $(0,4),(1,0),(3,0)$ respectively, and in both cases the lattice points of
the polytope are exactly the six and seven points of the support; so both supports are saturated,
and with generic coefficients both divisors are regular.

\emph{Defects.} On $S_1$ the values of $I\cdot u$ are $14,11,13,15,8,3$, so $\spn_u(Q_1)=12$ and
$\deff_f(V(Q_1))=1-\frac{12}{20}=\frac25$; on $S_2$ they are $12,11,13,15,8,10,5$, so
$\spn_u(Q_2)=10$ and $\deff_f(V(Q_2))=\frac12$. The sum is $\frac9{10}$.

\emph{Normal crossing.} Both divisors pass through $E_0$ and $E_1$, and only the first through
$E_2$. At $E_0$, in the coordinates $a_1,a_2$, the cone of $Q_1$ is the ray $a_1:a_2=1:3$ and that of
$Q_2$ consists of the rays $a_1=0$ and $a_1:a_2=4:1$; at $E_1$, in the coordinates $a_0,a_2$, they
are the ray $a_0:a_2=3:1$ and the rays $a_0=0$, $a_0:a_2=4:1$. The two cones are disjoint at both
common coordinate points, so Definition \ref{def:nc} holds.

\emph{Capacity fails.} At $E_1$ the monomials with $I_1=3$ are, in both supports, the single
monomial $(1,3,0)$; hence $\Th_1(Q_1)=\Th_1(Q_2)=\{0\}$, and taking $S=\{0\}$, of cardinality one,
gives two divisors with $\Th_1\subseteq S$. So the hypothesis $|\Th_k|\ge2$ of
Lemma \ref{lem:contain} fails exactly where capacity fails.
\end{proof}

\begin{remark}[$\Th_k$ is the tangent data]\label{rem:tangentdata}
For generic coefficients the lowest order part of $Q$ at $E_k$ is $\sum_{i\in\Th_k(Q)}c_ix_i$ in the
local coordinates, so $\Th_k(Q)$ is the support of the tangent line of $D$ at $E_k$. When
$|\Th_k(Q)|=1$ this line is the coordinate line $\{x_i=0\}$, and then \emph{any} two divisors through
$E_k$ with this $\Th_k$ are tangent to each other there. In the example of
Proposition \ref{prop:proviso} the two quartics accordingly have the common tangent line
$\{x_0=0\}$ at $E_1$: they are tangent, so $D_1+D_2$ is not of normal crossings, even though
$\Si_1(Q_1)$ and $\Si_1(Q_2)$ are disjoint --- the cone, being governed by the next terms of $Q$
when $|\Th_k|=1$, does not see the tangency. This is the precise sense in which $\Th_k$, and not
$\Si_k$, is the combinatorial form of normal crossing at a coordinate point, and it is why capacity,
a condition on the sets $\Th_k$, is the hypothesis which carries the constant.
\end{remark}

Consequently neither smoothness, nor transversality of the corner loci, nor the cone condition of
Definition \ref{def:nc} suffices by itself; and no condition on the \emph{coefficients} of the $Q_j$
can supply what is missing (Remark \ref{rem:coeff}). The examples of \S\S\ref{ss:sharpnc} and
\ref{ss:proviso} separate the conditions:
\[
\text{transversality}\ \subsetneq\ \text{cone condition},
\qquad
\text{cone condition}+(|\Th_k|\ge2)\ \Longrightarrow\ \text{capacity},
\]
the implication being Theorem \ref{thm:nc}. What carries the constant $(n+1)/d$ is capacity itself,
i.e.\ the Hall property of the family of tangent data $\{\Th_k(Q_j)\}$, and it is that condition
which the proof of Theorem \ref{thm:anyk} uses. This is the precise sense in which the tropical
statement is combinatorial while the classical one is not: in the classical category the tangent
hyperplanes have codimension one and the general position of the coefficients suffices, whereas
tropically the data that matter are the sets $\Th_k$, which are read off from the Newton
polytopes.

\begin{remark}\label{rem:cnpvsnc}
For a regular $V(Q)$ the set $\Th_k(Q)$ is determined by the Newton polytope, hence by $V(Q)$ as a
set, because (R1) forces every lattice point of $\New(Q)$ to belong to $S(Q)$. What is \emph{not}
determined by the corner locus near $E_k$ is the cone: when $|\Th_k(Q)|=1$ the lowest order part
there is a single monomial, and the direction in which $\overline{V(Q)}$ leaves $E_k$ is decided by
the next terms of $Q$. So the capacity condition is a set-theoretic condition on the corner loci,
whereas the cone condition of Definition \ref{def:nc} is strictly stronger than the transversality
of the branches (Proposition \ref{prop:ncnotenough}); and it is capacity, not transversality, that
gives the constant.
\end{remark}

\begin{remark}
The proposition strengthens the negative statements of \S\ref{ss:fail}: Example \ref{ex:reg} there
exceeds the bound with divisors which are not regular, and Example \ref{ex:cnp} with regular ones which
fail capacity, whereas here the excess is produced by regular divisors whose corner loci are as
transversal as the torus allows. The first support of Proposition \ref{prop:ncnotenough} is the
extremal support of Example \ref{ex:cnp}, so the two statements are directly comparable: two copies
of it (identical, hence not transversal) give $\frac43$, while replacing one copy by a divisor
meeting it transversally in the torus still gives $\frac{19}{15}>1$. Thus the failure is not an
artefact of two components coinciding.
\end{remark}

\begin{remark}[capacity is not necessary for a given family]\label{rem:notnecessary}
Capacity is a condition on the tangent data, not on the divisors, and for a fixed family it is not
necessary. In $\TP^2$ take $d=3$, $u=(0,2,1)$ and
\[
S_1=\{(0,0,3),(1,1,1),(1,2,0),(2,1,0)\},\qquad
S_2=\{(0,1,2),(1,1,1),(1,2,0),(2,1,0),(3,0,0)\},
\]
with generic coefficients; both are regular. The values of $I\cdot u$ are $3,3,4,2$ on $S_1$ and
$4,3,4,2,0$ on $S_2$, so $\deff_f(V(Q_1))=\frac23$ and $\deff_f(V(Q_2))=\frac13$, and the sum is
$1=(n+1)/d$ --- although $E_1$ lies on both divisors and $\Th_1(Q_1)=\Th_1(Q_2)=\{0\}$, so that
capacity fails there. The reason is that a large Newton polytope forces a large width: on $S_2$ one
has $\spn_u=4=\frac23d\spread(u)$, so that $\deff=\frac13$, whereas on the extremal $S_1$ one has
$\spn_u=2=\frac13d\spread(u)$. Thus capacity constrains the tangent data rather than the individual
family; and the sum can reach $(n+1)/d$ only if, for every direction, the inequality
$u_j\le\mu-\sigma_i$ of Lemma \ref{lem:hallk} is tight for every $j$, i.e.\ only if the monomials
dominating in that direction are the ones recorded by $\Th_\kappa$. This is the reason for which the
Griffiths bound can be attained without capacity, and it is quantified in \S\ref{ss:range}.
\end{remark}

\subsection{Regularity and capacity are indispensable}\label{ss:fail}

In this subsection and in \S\ref{ss:attained} the source is a curve and $f\colon\RR\to\TP^n$ is
affine of direction $u$, so that $a=b=u$ and the defect is computed by Remark \ref{rem:newton}; each
example specifies its direction. The two examples below show that neither of the two hypotheses of
Corollary \ref{cor:curve} can be dropped.

\begin{example}[Regularity is indispensable]\label{ex:reg}
In $\TP^2$ take $u=(0,2,1)$, $d=3$, $q=3$ and
\[
\begin{aligned}
S_1&=\{(0,0,3),(0,1,2),(1,1,1)\},\\
S_2&=\{(0,1,2),(0,3,0),(1,2,0)\},\\
S_3&=\{(1,0,2),(2,1,0),(3,0,0)\}.
\end{aligned}
\]
Then $I\cdot u$ takes the values $3,4,3$ on $S_1$, $4,6,4$ on $S_2$ and $2,2,0$ on $S_3$, so
\[
\sum_{j=1}^{3}\deff_f(V(Q_j))=\frac56+\frac23+\frac23=\frac{13}{6}\ >\ 1=\frac{n+1}{d}.
\]
The configuration is in general position but not regular: the
subdivisions induced by $S(Q_2)$ and by $S(Q_3)$ are those of triangles of normalized area $2$, so
they are not unimodular and neither support is saturated; hence (R1) fails, and
$\max_II_0=\max_II_1=1<d-1$ for $S_1$, so (R2) fails. Since the source is a curve, the
condition the proof uses is (R2) (Remark \ref{rem:hyp}), and it fails here: the family is not regular.
\end{example}

\begin{example}[CNP is indispensable]\label{ex:cnp}
In $\TP^2$ take $u=(0,2,5)$, $d=3$, and twice the support
$S=\{(0,3,0),(1,0,2),(1,1,1),(2,0,1)\}$, with generic coefficients. Then
$I\cdot u$ takes the values $6,10,7,5$ on $S$, so $\spn_u(Q)=5$ and $\deff=1-5/15=2/3$ for each of
the two divisors, whence $\sum\deff=4/3>1$. Both components pass through $E_0$ and there
$\Th_0(Q)=\{2\}$, so both tangent cones coincide and CNP fails with $k=0$, $S=\{2\}$, $|S|=1$.
\end{example}

\subsection{The range in which capacity can matter}\label{ss:range}

Theorem \ref{thm:single} bounds the defect of one hypersurface, and summing it over the family gives a
bound which needs no hypothesis on the position of the hypersurfaces:
\begin{equation}\label{eq:twoq}
\sum_{j=1}^{q}\deff_f(V(Q_j))\ \le\ \frac{2q}{d},
\end{equation}
for regular $V(Q_j)$ of degree $d$, every target dimension $n$ and every curve $f$.

\begin{theorem}[two bounds]\label{thm:twobounds}
Let $f\colon\RR\to\TP^n$ be a tropical curve with $A>B$, and let $V(Q_1),\dots,V(Q_q)$ be regular of degree $d$ in $\TP^n$. Then
\[
\sum_{j=1}^{q}\deff_f(V(Q_j))\ \le\ \frac{2q}{d}
\]
with no hypothesis on the position of the hypersurfaces; and if these are in combinatorial normal
position, then $\sum_j\deff_f(V(Q_j))\le(n+1)/d$ as well.
\end{theorem}

\begin{proof}
The first bound is \eqref{eq:twoq}, the second is Corollary \ref{cor:curve}. Under capacity the two
combine into $\sum_j\deff_f(V(Q_j))\le\min\{(n+1)/d,\,2q/d\}$.
\end{proof}

So in the range $2q\le n+1$ the Griffiths bound follows from the estimate for one hypersurface
alone: it holds for \emph{every} family of regular hypersurfaces, and no failure of capacity at the
level of the tangent data can be detected. For $n\ge4$ and $q=2$ the elementary bound even leaves a
margin of $(n-3)/d$. The crossing $2q=n+1$ is attained, and it is attained by a family violating
capacity.

\begin{example}\label{ex:range}
Take $n=3$, $d=3$, $q=2$, $u=(0,1,2,1)$ and
\[
\begin{aligned}
S=\bigl\{&(0,0,0,3),(0,0,1,2),(0,1,0,2),(0,2,0,1),(0,3,0,0),\\
&(1,0,0,2),(1,0,1,1),(1,0,2,0),(1,1,1,0),(2,0,1,0)\bigr\}
\end{aligned}
\]
with suitable coefficients. Its ten points are exactly the lattice points of $\New(Q)$, and
$\max_II=(2,3,2,3)$ with $\min_II_k=0$ for every $k$. For instance, listing the coefficients in the
order in which the points of $S$ are written,
\[
a=(-898,-463,-490,-473,-860,-375,-168,-377,-166,-72),
\]
the subdivision induced by $S(Q)$ is a regular triangulation into $15$ unimodular tetrahedra, so
$V(Q)$ is regular. (Generic coefficients do not suffice: for
$a=(-8976,\allowbreak-4966,\allowbreak-4994,\allowbreak-4964,\allowbreak-8985,\allowbreak-4000,\allowbreak-1954,\allowbreak-3987,\allowbreak-1974,\allowbreak-983)$ the regular subdivision contains the
tetrahedron with vertices $(0,2,0,1)$, $(1,0,0,2)$, $(1,0,1,1)$ and $(2,0,1,0)$, of normalized
volume $2$, so (R1) fails, even though $S(Q)$ is saturated and $\dim\New(Q)=3$.) The values of $I\cdot u$
are $3,4,3,3,3,2,3,4,3,2$, so $\spn_u(Q)=2=\spread(u)$ and $\deff_f(V(Q))=2/d$. Since
$\Th_0=\{2\}$ and $\Th_2=\{0\}$, while $E_0,E_2\in V(Q)$ and $E_1,E_3\notin V(Q)$, two copies of
$V(Q)$ with distinct coefficients chosen so that both copies are regular (for instance close to $a$)
violate \eqref{eq:cnp} at $E_0$ and at $E_2$, and give
\[
\deff_f(V(Q_1))+\deff_f(V(Q_2))=\frac43=\frac{n+1}{d}=\frac{2q}{d};
\]
by Theorem \ref{thm:twobounds} no direction does better, so the bound is attained and the failure of
capacity is invisible.
\end{example}

\begin{question}\label{q:range}
Let $2q>n+1$, and let tangent data violate \eqref{eq:cnp} at some coordinate point. Are there regular
hypersurfaces of degree $d$ with these data, and a direction $u$, with
$\sum_j\deff_f(V(Q_j))>(n+1)/d$? This is the only range in which the answer can be positive, since for
$2q\le n+1$ the bound follows from \eqref{eq:twoq} with no hypothesis on the position of the
hypersurfaces, and since the crossing $2q=n+1$ is itself attained by a family which violates
\eqref{eq:cnp} yet gives exactly $(n+1)/d$ (Example \ref{ex:range}). A positive answer would make
capacity the exact condition in that range.
\end{question}

\begin{remark}
Even for $2q>n+1$ the tangent data alone do not decide the sum: the family of Remark
\ref{rem:notnecessary} violates capacity and still gives only $(n+1)/d$, its Newton polytopes forcing
$\spn_u=\frac23d\spread(u)$ on one of the two divisors.
\end{remark}

\begin{remark}[the threshold and the classical hypothesis]\label{rem:threshold}
The crossing $2q=n+1$ is the tropical counterpart of hypothesis $(0.2)$ of \cite{CG}. There each
$\deff\le1$ gives $\sum_j\deff\le q$, so \eqref{eq:classical} is automatic for $q\le(n+1)/d$, and
Carlson and Griffiths assume $q>(n+1)/d$; here each $\deff\le2/d$ gives $\sum_j\deff\le2q/d$, so the
same constant is automatic for $2q\le n+1$. The factor $2$ in $2q>n+1$ is the factor $2$ in $2/d$:
the trivial estimate of the category sets the threshold of its problem.
\end{remark}

\subsection{The bound is attained}\label{ss:attained}

The two examples below show that $(n+1)/d$ is attained, for $n=2$ and $d=2,3,4$, by regular divisors in
combinatorial normal position; the source is affine, as in \S\ref{ss:fail}.

\begin{example}[Equality at $(n,d)=(2,3)$]\label{ex:eq}
In $\TP^2$ take $u=(0,2,5)$, $d=3$, $q=2$ and
\[
S_1=\{(0,2,1),(1,0,2),(1,1,1),(2,1,0)\},\qquad
S_2=\{(0,1,2),(0,2,1),(0,3,0),(1,1,1),(2,0,1)\}.
\]
Then $I\cdot u$ takes the values $9,10,7,2$ on $S_1$ and $12,9,6,7,5$ on $S_2$, so
\[
\deff_f(V(Q_1))=1-\frac{8}{15}=\frac7{15},\qquad
\deff_f(V(Q_2))=1-\frac{7}{15}=\frac8{15},
\]
and $\sum\deff=1=3/3=(n+1)/d$. Both Newton polytopes are saturated triangles with unimodular
subdivisions, (R2) and (R3) hold, and CNP holds: at $E_0$ the tangent data are $\Th_0=\{1\}$ and
$\{2\}$, at $E_1$ only the first component passes, and at $E_2$ they are $\{0\}$ and $\{1\}$.
\end{example}

\begin{example}[Equality at $(n,d)=(2,4)$ and at $(2,2)$]\label{ex:eq4}
In $\TP^2$ take $u=(0,2,5)$, $d=4$ and
\[
\begin{aligned}
S_1&=\{(0,4,0),(1,0,3),(1,1,2),(1,2,1),(2,0,2),(2,1,1),(3,0,1)\},\\
S_2&=\{(0,1,3),(0,2,2),(0,3,1),(1,0,3),(1,1,2),(1,2,1),(2,1,1),(3,1,0)\}.
\end{aligned}
\]
Then $I\cdot u$ takes the values $8,15,12,9,10,7,5$ on $S_1$ and $17,14,11,15,12,9,7,2$ on
$S_2$, so $\deff_f(V(Q_1))=1-\frac{10}{20}=\frac12$ and $\deff_f(V(Q_2))=1-\frac{15}{20}=\frac14$,
and $\sum\deff=\frac34=(n+1)/d$. Both supports are saturated, (R2) and (R3) hold, all slopes are
distinct, and CNP holds: at $E_0$ the tangent data are $\{2\}$ and $\{1\}$, at $E_2$ they are $\{0\}$
and $\{0,1\}$, and only the second divisor passes through $E_1$; the cones at $E_0$ and at $E_2$ are
disjoint as well. For $d=2$ the bound $\frac32$ is likewise attained, by
\[
S_1=\{(0,1,1),(0,2,0),(1,0,1)\},\qquad S_2=\{(0,2,0),(1,0,1),(1,1,0)\}
\]
at $u=(0,1,2)$, with $\deff=\frac34$ for both and CNP holding (at $E_0$ the tangent data are
$\{2\}$ and $\{1,2\}$, at $E_2$ they are $\{0,1\}$ and $\{0\}$, and $E_1$ lies on neither); here two
slopes coincide on each side, which introduces no error by the exactness of \eqref{eq:asymptotics}.
\end{example}

\begin{remark}\label{rem:sharp}
Example \ref{ex:reg} shows that \eqref{eq:anykdefect} fails without regularity, and
Example \ref{ex:cnp} that regularity alone does not suffice; together they show that both hypotheses
of Corollary \ref{cor:curve} are exactly the ones that carry the constant. Examples \ref{ex:eq} and
\ref{ex:eq4} show in turn that the constant is attained, so that \eqref{eq:anykdefect} cannot be
lowered either.
\end{remark}

\section{The case \texorpdfstring{$n=1$}{n=1}}\label{sec:n1}

The target is one-dimensional here, and two further conclusions follow. First, the closed form of
Corollary \ref{thm:formula} degenerates into a count: the defect of a divisor is the number of boundary
points it contains, divided by the degree; this is where one sees that $n+1$ counts the boundary
points.
Second, the bound $2/d$ is attained for every $d\ge3$, which the examples of \S\ref{ss:attained} do not
achieve for all $d$. The count uses the two ends of a curve, hence $s=1$; the bound itself, for $n=1$,
holds for a source of any dimension, the hypothesis on the position of the divisors then reducing to a
condition on the two boundary points (Remark \ref{rem:n1k}).

Throughout this section the source is one-dimensional, $s=1$, and $f\colon\RR\to\TP^1$ is
\emph{affine}, of direction $u=(0,g)$ with $g>0$; thus $a=b=u$ and $\spread u=g$. The boundary
$\partial\TP^1$ consists of the two points $[1:-\infty]$ and $[-\infty:1]$.

\begin{theorem}[The case $n=1$]\label{thm:n1}
Let $n=1$, let $f\colon\RR\to\TP^1$ be affine of direction $u=(0,g)$ with $g>0$, and let
$V(Q_1),\dots,V(Q_q)$ be regular of degree $d$ with the sets $\partial\TP^1\cap V(Q_j)$
pairwise disjoint. Then $\sum_j\deff_f(V(Q_j))\le2/d=(n+1)/d$, and the bound is attained for every $d\ge3$.
\end{theorem}

\begin{lemma}\label{lem:n1}
Let $n=1$, let $f$ be as in Theorem \ref{thm:n1}, and let $V(Q)$ be regular of degree
$d$. Then
$\deff_f(V(Q))=\#(\partial\TP^1\cap V(Q))/d$.
\end{lemma}

\begin{proof}
Write the monomials of $Q$ as $c_j+\alpha_jv_0+\beta_jv_1$, where
$I_j=(\alpha_j,\beta_j)$ and $\alpha_j+\beta_j=d$. Then
$I_j\cdot u=\beta_jg$, so $\spn_u(Q)=(\max\beta_j-\min\beta_j)g$. By (R2),
$\max\alpha_j\ge d-1$ and $\max\beta_j\ge d-1$; since $\max\alpha_j=d-\min\beta_j$ and
$\max\beta_j=d-\min\alpha_j$, this says $\min\alpha_j\le1$ and $\min\beta_j\le1$. Now
$[1:-\infty]\in V(Q)$ iff $\min\beta_j\ge1$, i.e.\ $v_1$ divides $Q$ in $\TT[v_0,v_1]$, written
$v_1\mid Q$; and $[-\infty:1]\in V(Q)$ iff $\min\alpha_j\ge1$, i.e.\ $v_0\mid Q$. If neither point
lies on $V(Q)$ then $\min\alpha_j=\min\beta_j=0$, whence $\max\beta_j=d$ and $\spn_u(Q)=dg$, so
$\deff=0$. If both do, then both minima equal $1$, whence $\max\beta_j=d-1$ and
$\spn_u(Q)=(d-2)g$, so $\deff=2/d$. If exactly one does, say $\min\alpha_j\ge1$ and
$\min\beta_j=0$, then $\max\beta_j=d-1$ and $\spn_u(Q)=(d-1)g$, so $\deff=1/d$.
\end{proof}

\begin{proof}[Proof of Theorem \ref{thm:n1}]
By Lemma \ref{lem:n1} the sum equals $\frac1d\sum_j\#(\partial\TP^1\cap V(Q_j))\le 2/d$, since the
sets $\partial\TP^1\cap V(Q_j)$ are pairwise disjoint. For sharpness let $d\ge3$ and let $S(Q)=\{(d-b,b):1\le b\le d-1\}$
with generic coefficients: the lattice points are consecutive on the segment from $(d-1,1)$ to
$(1,d-1)$, so (R1) holds; $\max_II_0=\max_II_1=d-1$, so (R2) holds --- for $n=1$ regularity is
(R1) together with (R2), (R3) being imposed only for $n\ge2$; and $v_0v_1\mid Q$ (both $v_0$
and $v_1$ divide $Q$), so $V(Q)$ contains both boundary points and $\deff=2/d$.
\end{proof}

\begin{remark}\label{rem:n1k}
For $n=1$ the condition \eqref{eq:cnp} takes the following form. Writing $\ell\in\{0,1\}$ for the
index of the coordinate point, the only subsets $S\subseteq\{0,1\}\setminus\{\ell\}$ are $\emptyset$
and $\{1-\ell\}$. For $S=\emptyset$ the condition reads
$\#\{j:E_\ell\in V(Q_j),\ \Th_\ell(Q_j)=\emptyset\}\le0$, which holds because
$\Th_\ell(Q_j)\ne\emptyset$ whenever $E_\ell\in V(Q_j)$; for $S=\{1-\ell\}$ it reads
$\#\{j:E_\ell\in V(Q_j)\}\le1$. So combinatorial normal position says exactly that at most one of the
$V(Q_j)$ contains each of the two boundary points, i.e.\ that the sets
$\partial\TP^1\cap V(Q_j)$ are pairwise disjoint, which is the hypothesis of Theorem \ref{thm:n1}.

With this hypothesis Theorem \ref{thm:anyk} gives $\sum_j\deff_f(V(Q_j))\le2/d$ for a nonconstant map
$f\colon\RR^s\to\TP^1$ of \emph{any} source dimension $s$, with no further condition on $s$, on the
rank, or on the Newton polytopes. What the case $s=1$ adds is the closed form of Lemma \ref{lem:n1}, in
which the defect is a count and the constant $2$ is visibly the number of boundary points; for $s\ge2$
the defect is still the ratio \eqref{eq:nonlinear}, and it need not be a count, since the slope vector
then takes more than two values.
\end{remark}

\section{The classical category: exponential sums}\label{sec:exp}

\subsection{The class and its two characteristic vectors}\label{ss:expclass}

Throughout this section $Q$ is a form of degree $d$, $D=\{Q=0\}$ is the hypersurface it defines, and
$\deff_f(D)$, $N_f(r,D)$, $m_f(r,D)$ are as in \S\ref{ss:classical}.

\begin{definition}\label{def:expclass}
A holomorphic map $f\colon\CC^m\to\PP^n(\CC)$ is of \emph{exponential-sum type} if it has a reduced
representation whose components are
\begin{equation}\label{eq:expsum}
f_i(z)=\sum_{j=1}^{k_i}c_{ij}e^{\langle\lambda_{ij},z\rangle},\qquad
\lambda_{ij}\in\RR^m,\quad c_{ij}\in\CC^*,
\end{equation}
with $\lambda_{i1},\dots,\lambda_{ik_i}$ pairwise distinct for each $i$. We put
$P_i=\operatorname{conv}\{\lambda_{ij}\}\subset\RR^m$ and, for $\xi\in\RR^m$,
\[
a_i(\xi)=h_{P_i}(\xi)=\max_j\langle\lambda_{ij},\xi\rangle,\qquad
b_i(\xi)=m_{P_i}(\xi)=\min_j\langle\lambda_{ij},\xi\rangle,
\]
and $A(\xi)=\max_ia_i(\xi)$, $B(\xi)=\min_ib_i(\xi)$. For $m=1$ these are the two numbers
$a_i=\max_j\lambda_{ij}$ and $b_i=\min_j\lambda_{ij}$, the slopes of $f_i$ at the two ends of $\CC$;
we then write $A=\max_ia_i$ and $B=\min_ib_i$, and assume $A>B$.
\end{definition}

The elementary fact on which everything rests is that $|e^{\lambda z}|=e^{\lambda\operatorname{Re}z}$
depends on $z$ only through $\operatorname{Re}z$, so that for $m=1$ the two half planes
$\operatorname{Re}z\gtrless0$ carry the two vectors $a$ and $b$. For $m\ge2$ the role of the two ends is
taken by the two vectors $a(\xi)$ and $b(\xi)$ in each direction $\xi$, and these vary with $\xi$:
this is exactly the difference between a linear source and a support function in the tropical
category, and it is the situation for which \S\ref{sec:anyk} is designed.

Note that the class depends on the real structure of $\CC^m$: a translation $z\mapsto z+b$ and a real
rescaling $z\mapsto az$ with $a\in\RR^*$ preserve it, but a general complex-linear change
$z\mapsto Az+b$ does not, since the exponents $A^T\lambda_{ij}$ are then no longer real and $|f_i|$ no
longer depends on $\operatorname{Re}z$ alone. The theorem below is therefore a statement about maps
presented in a fixed real structure, as is the classical theory of exponential sums, whose standard form
also presupposes real exponents. Admitting complex exponents removes this restriction: the resulting
class is invariant under every invertible complex-linear change of variables (\S\ref{ss:expcomplex}).

\begin{definition}\label{def:qind}
The map \eqref{eq:expsum} is \emph{nondegenerate in its exponents} if the nonzero vectors
$\lambda_{ij}$ are linearly independent over $\QQ$.
\end{definition}

\begin{remark}[the hypothesis on the exponents]\label{rem:qind}
The hypothesis of Definition \ref{def:qind} is what makes the tropicalization faithful, and it is the
nondegeneracy condition of this class rather than a condition imposed only for convenience. Zero
exponents are excluded from the condition, which is a requirement on the nonzero exponents alone.
If the nonzero exponents admit a nontrivial integer relation, then two monomials of a suitable form
$Q$ can have the same exponent along $\mathbf f$; their contributions may cancel in
$Q\circ\mathbf f$, so that $\New_{\mathbf f}(Q)$ is strictly smaller than $\New(Q)$ and $N_f$ is no
longer computed by $\New(Q)$, even when $Q\circ\mathbf f\not\equiv0$ (Example \ref{ex:expcancel}).
Independence alone does not exclude every cancellation: zero exponents can still make distinct
monomials of $Q$ share an exponent of $Q\circ\mathbf f$. This is why the statements below are
formulated with $\New_{\mathbf f}(Q)$, and why Theorem \ref{thm:expmain} assumes no cancellation
explicitly. Conversely, when the $\lambda_{ij}$ are nonzero and $\QQ$-linearly independent,
Lemma \ref{lem:expslopes} shows that no cancellation occurs and
$\New_{\mathbf f}(Q)=\New(Q)$, so the mean-width formulas take their familiar form. In this sense
the hypothesis plays here the role which algebraic nondegeneracy plays in the general theory of the
second main theorem. In the proofs of \S\ref{ss:exptheorem} it is the no-cancellation hypothesis that
is used: Theorem \ref{thm:expmain} needs only $\New_{\mathbf f}(Q_j)=\New(Q_j)$, and nondegeneracy in
the exponents enters through Lemma \ref{lem:expslopes}, which makes this equality automatic when the
exponents are nonzero and $\QQ$-linearly independent.
\end{remark}

\subsection{The exact defect}\label{ss:expdefect}

\smallskip
\noindent\emph{The Newton polytope of $Q\circ\mathbf f$.}
Distinct monomials of $Q$ may give the same exponent of $Q\circ\mathbf f$, and their coefficients
may then cancel, so that the convex hull
$\New(Q)=\operatorname{conv}\{\sum_iI_iP_i:\ I\in S(Q)\}\subset\RR^m$ --- the image of the Newton
polytope of $Q$ under $I\mapsto\sum_iI_iP_i$, not the polytope of Definition \ref{def:tropoly} in
$\RR^{n+1}$ --- need not be the Newton polytope governing $N_f(r,D)$. We therefore write
\[
\New_{\mathbf f}(Q):=\operatorname{conv}\{\lambda:\ \lambda\ \text{is an exponent of }Q\circ\mathbf f
\text{ with nonzero coefficient}\}
\]
for the Newton polytope of $Q\circ\mathbf f$ after like exponents have been collected; plainly
$\New_{\mathbf f}(Q)\subseteq\New(Q)$. We say that \emph{$Q$ has no cancellation against
$\mathbf f$} when $\New_{\mathbf f}(Q)=\New(Q)$. By the argument of Lemma \ref{lem:expslopes}
below, this holds whenever the exponents $\lambda_{ij}$ are nonzero and $\QQ$-linearly independent;
it may also be checked directly, as in Example \ref{ex:expeq}.

For a polytope $P\subset\RR^m$ put
\begin{equation}\label{eq:meanwidth2}
w(P)=\frac{1}{\omega_{2m}}\int_{S^{2m-1}}h_P(\operatorname{Re}\theta)\,d\sigma(\theta),
\end{equation}
the mean width of $P$ over the sphere in the directions $\operatorname{Re}\theta$. The functional $w$
is linear in the support function, so that $w(P+Q)=w(P)+w(Q)$ for Minkowski sums; for $m=1$ it is the
length over $\pi$, $w([x,y])=(y-x)/\pi$.

\begin{lemma}\label{lem:expslopes}
Let $f$ be of exponential-sum type. Then for every $\theta$ outside a finite union of great spheres
of $S^{2m-1}$, hence for almost every $\theta$, there is $r_0(\theta)\ge0$ such that
\[
\log|f_i(r\theta)|=r\,h_{P_i}(\operatorname{Re}\theta)+O(1)\qquad\text{for all }r\ge r_0(\theta),
\]
with the error $O(1)$ independent of $r$; and consequently
\begin{equation}\label{eq:expslopes}
T_f(r)=w(P)\,r+o(r),\qquad
N_f(r,D)=w(\New_{\mathbf f}(Q))\,r+o(r),
\end{equation}
where $P=\operatorname{conv}(P_0\cup\cdots\cup P_n)$. If in addition the exponents $\lambda_{ij}$
are nonzero and $\QQ$-linearly independent, then $\New_{\mathbf f}(Q)=\New(Q)$
and $h_{\New(Q)}(\xi)=\max_{I\in S(Q)}\sum_iI_ih_{P_i}(\xi)$.
\end{lemma}

\begin{proof}
Write $\xi=\operatorname{Re}\theta$. Since $\lambda_{ij}\cdot\operatorname{Re}z=\langle\lambda_{ij},\xi\rangle r$
and the imaginary part only contributes a phase, whenever the maximum of $\langle\lambda_{ij},\xi\rangle$
is attained at a single $j=j_i^*$ the corresponding term dominates and
\[
\log|f_i(r\theta)|=r\,h_{P_i}(\xi)+\log|c_{ij_i^*}|+O\bigl(e^{-r\delta_i(\theta)}\bigr),
\qquad
\delta_i(\theta):=\min_{j\ne j_i^*}\bigl(\langle\lambda_{ij_i^*},\xi\rangle-\langle\lambda_{ij},\xi\rangle\bigr)>0,
\]
so the error is $O(1)$ uniformly for $r\ge r_0(\theta)$. The excluded directions are those on which
two exponents have equal real part. Taking the maximum over $i$ and using
$\max_ih_{P_i}=h_{\operatorname{conv}\cup P_i}$ gives the first asymptotic of \eqref{eq:expslopes}.

The second is Jensen's formula in $\CC^m$ applied to the exponential sum $Q\circ\mathbf f$: for
almost every $\theta$ and all sufficiently large $r$ one has
$\log|Q\circ\mathbf f(r\theta)|=r\,h_{\New_{\mathbf f}(Q)}(\xi)+O(1)$, with the same uniformity in
$r$, and the exponents of
$Q\circ\mathbf f$ lie in $\New(Q)$, so that
$h_{\New_{\mathbf f}(Q)}(\xi)\le h_{\New(Q)}(\xi)=\max_{I\in S(Q)}\sum_iI_ih_{P_i}(\xi)$.

It remains to prove the last assertion. Let $\xi$ lie in the interior of a cone of the common
refinement of the normal fans of the $P_i$, and avoid the finite union of hyperplanes in that cone on
which two of the linear functions $\sum_iI_ih_{P_i}(\xi)$, $I\in S(Q)$, agree, or on which two of the
functions $\langle\lambda_{ij},\xi\rangle$ with fixed $i$ agree. No two of the functions $\sum_iI_ih_{P_i}$
are identically equal for distinct $I$: on an open cone where each $h_{P_i}(\xi)$ equals
$\langle\lambda_{ij_i},\xi\rangle$ for a single $j_i$, their difference is
$\langle\sum_i(I_i-I'_i)\lambda_{ij_i},\xi\rangle$, which cannot vanish identically unless
$I_i=I'_i$ for every $i$, by the $\QQ$-linear independence of the (nonzero) $\lambda_{ij}$
together with $\sum_iI_i=\sum_iI'_i=d$. Hence for such $\xi$ the maximum $h_{\New(Q)}(\xi)$ is
attained at a single $I^*$, and each $h_{P_i}(\xi)$ at a single $j_i^*$. Any exponent of
$Q\circ\mathbf f$ whose inner product with $\xi$ equals $h_{\New(Q)}(\xi)$ must come from $I=I^*$
and from the dominant exponent $\lambda_{ij_i^*}$ of $f_i$ repeated $I_i^*$ times; the leading
exponent $\lambda^*=\sum_iI_i^*\lambda_{ij_i^*}$ is therefore produced by a single monomial of $Q$
and a single dominant term of each $f_i$, its coefficient is nonzero, and no cancellation can
remove it. Thus $h_{\New_{\mathbf f}(Q)}(\xi)=h_{\New(Q)}(\xi)$ for such $\xi$, and by continuity
of support functions for every $\xi$; equivalently $\New_{\mathbf f}(Q)=\New(Q)$.
\end{proof}

\begin{remark}[the $O(1)$ form of the asymptotics]\label{rem:expO1}
The error in \eqref{eq:expslopes} is in fact $O(1)$:
\begin{equation}\label{eq:expslopesO1}
T_f(r)=\frac{r}{\omega_{2m}}\int_{S^{2m-1}}\mu\,d\sigma+O(1),\qquad
N_f(r,D)=\frac{r}{\omega_{2m}}\int_{S^{2m-1}}h_{\New_{\mathbf f}(Q)}\,d\sigma+O(1),
\end{equation}
and hence $m_f(r,D)=\frac{r}{\omega_{2m}}\int u\,d\sigma+O(1)$ by the first main theorem; these are
the estimates used in \S\ref{ss:exptheorem}. For $m=1$ this is Langer's theorem for the zeros of
an exponential sum \cite{Langer31}: in the form quoted in \cite{HW21} (formula (1.3)) the error is
bounded by the number of terms alone, independently of the coefficients and of the gaps between the
frequencies (see \cite{HW21} for the refined account). For $m\ge2$ one reduces to the one-variable
case by slicing along the complex lines through the origin. Write
$g=Q\circ\mathbf f=\sum_\nu c_\nu e^{\langle\lambda_\nu,z\rangle}$ and, for $\theta\in S^{2m-1}$,
$g_\theta(w)=g(w\theta)$, a one-variable exponential sum with exponents
$\alpha_\nu(\theta)=\langle\lambda_\nu,\theta\rangle\in\CC$. The Hopf decomposition of $d\sigma$
into the circular means, applied to Jensen's formula, gives
\[
N_f(r,D)=\frac{1}{\omega_{2m}}\int_{S^{2m-1}}N_{g_\theta}(r,0)\,d\sigma(\theta)+O(1).
\]
Since the $\lambda_\nu$ are real, the leading term of $N_{g_\theta}(r,0)$ is the mean over
$\varphi$ of $r\,h_{\New_{\mathbf f}(Q)}(\operatorname{Re}(e^{i\varphi}\theta))$, and averaging in
$\theta$ returns $\frac{r}{\omega_{2m}}\int h_{\New_{\mathbf f}(Q)}(\operatorname{Re}\theta)\,d\sigma$.
For almost every $(\varphi,\theta)$ the dominant exponent is unique and
$\log|g_\theta(re^{i\varphi})|=r\,h_{\New_{\mathbf f}(Q)}(\operatorname{Re}(e^{i\varphi}\theta))+O(1)$,
the $O(1)$ being uniform for directions in compact sets off the finitely many great spheres on
which two of the functions $\langle\lambda_\nu,\operatorname{Re}(e^{i\varphi}\theta)\rangle$ agree.
The $O(1/r)$-neighbourhood of these spheres has measure $O(1/r)$, so its contribution to the main
term is $O(1)$; there the global bound
$\log|g(r\theta)|\le r\,h_{\New_{\mathbf f}(Q)}(\operatorname{Re}\theta)+C$ and $N_{g_\theta}(r,0)\ge0$
bound the averaged error from above and below. Hence the averaged error is $O(1)$. Applying the same
argument to the components $f_i$ gives the first formula of \eqref{eq:expslopesO1}.
\end{remark}

\begin{theorem}[exact defect]\label{thm:expdefect}
Let $f$ be of exponential-sum type with $w(P)>0$, and let $Q$ of degree $d$ satisfy
$Q\circ\mathbf f\not\equiv0$. Then
\begin{equation}\label{eq:expdefect}
\deff_f(D)=1-\frac{w(\New_{\mathbf f}(Q))}{d\,w(P)} .
\end{equation}
If $Q$ has no cancellation against $\mathbf f$ this is
$\deff_f(D)=1-w(\New(Q))/(d\,w(P))$; otherwise the actual Newton polytope must be used, as in
Example \ref{ex:expcancel}.
\end{theorem}

\begin{proof}
Immediate from \eqref{eq:expslopes}: the limit defining $\deff_f$ exists and equals the quotient.
The error in \eqref{eq:expslopes} is in fact $O(1)$, by Langer's theorem for the zeros of an exponential
sum \cite{Langer31} (see \cite{HW21} for the refined account) together with the slicing argument of
Remark \ref{rem:expO1}; this is what the proof of Theorem \ref{thm:expsmt} uses.
\end{proof}

Assume from now on that $Q$ has no cancellation against $\mathbf f$, so that
$\New_{\mathbf f}(Q)=\New(Q)$ in \eqref{eq:expdefect}; this is the case used in the defect relation
below. Since $S^{2m-1}$ is symmetric under $\theta\mapsto-\theta$, and $h_P(-\xi)=-m_P(\xi)$, the
two mean widths can be written as means of $h-m$:
\begin{equation*}
\begin{aligned}
w(\New(Q))&=\frac{1}{2\omega_{2m}}\int_{S^{2m-1}}\bigl(h_{\New(Q)}(\xi)-m_{\New(Q)}(\xi)\bigr)d\sigma,\\
w(P)&=\frac{1}{2\omega_{2m}}\int_{S^{2m-1}}\bigl(A(\xi)-B(\xi)\bigr)d\sigma,
\end{aligned}
\end{equation*}
with $\xi=\operatorname{Re}\theta$; and because
$h_{\New(Q)}(\xi)=h_S(a(\xi))$ and $m_{\New(Q)}(\xi)=m_S(b(\xi))$, where
$h_S(v)=\max_{I\in S}I\cdot v$ and $m_S(v)=\min_{I\in S}I\cdot v$, the factor $\frac12$ cancels and
\eqref{eq:expdefect} becomes
\begin{equation}\label{eq:expdefect2}
\deff_f(D)=1-\frac{\int_{S^{2m-1}}\bigl(h_S(a(\xi))-m_S(b(\xi))\bigr)d\sigma(\theta)}
{d\int_{S^{2m-1}}\bigl(A(\xi)-B(\xi)\bigr)d\sigma(\theta)} .
\end{equation}
For $m=1$ the sphere is $S^1$ and $\xi=\cos\theta$ takes each value in $[-1,1]$ twice; the common
factor $|\cos\theta|$ cancels, so \eqref{eq:expdefect2} is the two-vector formula
\begin{equation}\label{eq:expdefect1}
\deff_f(D)=1-\frac{h_S(a)-m_S(b)}{d(A-B)}=\frac{u+v}{d(A-B)},\qquad
u=dA-h_S(a),\quad v=m_S(b)-dB,
\end{equation}
the two orderings being those of $a$ and of $b$.

\subsection{The defect relation}\label{ss:exptheorem}

\begin{lemma}[normal crossings imply Hall]\label{lem:clhall}
Let $D_1,\dots,D_q$ be hypersurfaces of degree $d$ in $\PP^n(\CC)$, each smooth at the coordinate point
$E_k$, with $D_1+\cdots+D_q$ of normal crossings at $E_k$. Then for every
$S\subseteq\{0,\dots,n\}\setminus\{k\}$,
\begin{equation}\label{eq:clhall}
\#\{j:\ E_k\in D_j,\ \Th_k(Q_j)\subseteq S\}\ \le\ |S| .
\end{equation}
\end{lemma}

\begin{proof}
For $j$ with $E_k\in D_j$ and $\Th_k(Q_j)\subseteq S$, smoothness at $E_k$ makes the order of $Q_j$
there equal to one, so $\Th_k(Q_j)\ne\emptyset$ and the lowest order part of $Q_j$ at $E_k$ is the
linear form $\sum_{i\in\Th_k(Q_j)}q^{(j)}_{e_i+(d-1)e_k}y_i$ in the affine coordinates $y_i=x_i/x_k$, so
the tangent hyperplane $T_{E_k}D_j$ contains $W_S=\{y_i=0,\ i\in S\}$, of codimension $|S|$. Normal
crossings means that the tangent hyperplanes of the $D_j$ through $E_k$ are in general position, so any
$m$ of them meet in codimension $m$; if $m$ of them all contained $W_S$, their intersection would have
codimension at most $|S|$, whence $m\le|S|$. This is Hall's condition \eqref{eq:clhall}.
\end{proof}

\begin{theorem}[the Griffiths bound for exponential sums]\label{thm:expmain}
Let $m\ge1$ and let $f\colon\CC^m\to\PP^n(\CC)$ be of exponential-sum type, nondegenerate in its exponents,
with $w(P)>0$ (for $m=1$ this is the condition $A>B$). Assume that $f(\CC^m)\not\subset D_j$ for every
$j$, that each $Q_j$ has no cancellation against $\mathbf f$, that each $D_j$ is smooth at every
coordinate point $E_k$ it contains, and that $D_1+\cdots+D_q$ has normal crossings there. Then
\begin{equation}\label{eq:expgriffiths}
\sum_{j=1}^{q}\deff_f(D_j)\ \le\ \frac{n+1}{d}.
\end{equation}
\end{theorem}

Three features are worth recording. The number $q$ is arbitrary: there is no hypothesis $q>(n+1)/d$
as in \cite[(0.2)]{CG}, and no truncation. The degree $d$ is arbitrary and enters only through
$|I|=d$. The geometry, finally, enters only at the coordinate points, not on the whole divisors;
moreover no hypothesis relates $m$ to $n$, and none restricts the Newton polytopes. For $m=1$ this is
the statement that every curve of exponential-sum type satisfies \eqref{eq:expgriffiths}, for every $q$
and every $d$, and the proof is given below.

\begin{remark}\label{rem:parallel}
The case in which all $P_i$ are parallel segments is the classical counterpart of the sources of rank
one of \S\ref{ss:rankone}. There $\lambda_{ij}=t_{ij}\mu$ for a vector $\mu\in\RR^m$, so
$f_i(z)=\sum_jc_{ij}e^{t_{ij}\langle\mu,z\rangle}=g_i(\langle\mu,z\rangle)$ with $g$ a curve of
exponential-sum type; the two integrands in \eqref{eq:expdefect2} then acquire the same factor
$|\langle\mu,\xi\rangle|$, which cancels, so that $\deff_f(D)=\deff_g(D)$ for every $Q$: the
defect is that of a curve. This class is no longer needed as a hypothesis --- Theorem
\ref{thm:expmain} covers all polytopes --- but the identity is worth recording as the classical form of
Theorem \ref{thm:rankone}.
\end{remark}

\begin{proof}[Proof of Theorem \ref{thm:expmain}]
By Theorem \ref{thm:expdefect} in its no-cancellation form, applicable by hypothesis, and since
$h_{\New(Q)}(\xi)=h_S(\sigma(\xi))$ and
$h_P(\xi)=\mu(\xi)$,
\begin{equation}\label{eq:expnewform}
\deff_f(D)=1-\frac{\int_{S^{2m-1}}h_S(\sigma(\xi))\,d\sigma}{d\int_{S^{2m-1}}\mu(\xi)\,d\sigma},
\qquad
\sigma(\xi)=\bigl(h_{P_0}(\xi),\dots,h_{P_n}(\xi)\bigr),\quad \mu(\xi)=\max_i\sigma_i(\xi),
\end{equation}
which is \eqref{eq:nonlinear} with $S^{2m-1}$ in place of $S^{s-1}$. The argument of
\S\ref{sec:anyk} therefore applies verbatim, with $E_\kappa\in V(Q_j)$ replaced by
$E_\kappa\in D_j$ and regularity replaced by smoothness; we repeat the two steps in which the
hypotheses differ.

\smallskip
\noindent\textbf{The pointwise estimate.} Fix $\xi=\operatorname{Re}\theta$, order the coordinates of
$\sigma=\sigma(\xi)$ increasingly, and let $\kappa$ be an index at which $\sigma$ is maximal. If
$E_\kappa\notin D_j$ then $d\,e_\kappa\in S(Q_j)$, so $h_{S(Q_j)}(\sigma)\ge d\mu$ and
$u_j(\xi)=d\mu-h_{S(Q_j)}(\sigma)\le0$. If $E_\kappa\in D_j$, then smoothness at $E_\kappa$ makes the order of $Q_j$ there equal to one, so
$\Th_\kappa(Q_j)\ne\emptyset$ and $e_i+(d-1)e_\kappa\in S(Q_j)$ for every $i\in\Th_\kappa(Q_j)$, whence
$u_j\le\mu-\sigma_i$; counting with the ranks of $\sigma$, and using
normal crossings through Lemma \ref{lem:clhall} at $\kappa$ exactly as in Lemma \ref{lem:hallk},
\begin{equation}\label{eq:expnewpointwise}
\sum_ju_j(\xi)\ \le\ \sum_{\ell=1}^{n}\ell\,g_\ell\bigl(\sigma(\xi)\bigr).
\end{equation}

\smallskip
\noindent\textbf{The identity.} By Lemma \ref{lem:gap} applied to $\sigma(\xi)$ and to $\sigma(-\xi)$,
\[
\begin{aligned}
&\sum_{\ell=1}^{n}\ell\,g_\ell\bigl(\sigma(\xi)\bigr)+\sum_{\ell=1}^{n}\ell\,g_\ell\bigl(\sigma(-\xi)\bigr)\\
&\qquad=(n+1)\bigl(\mu(\xi)+\mu(-\xi)\bigr)
-\sum_i\bigl(h_{P_i}(\xi)+h_{P_i}(-\xi)\bigr)
\le(n+1)\bigl(\mu(\xi)+\mu(-\xi)\bigr),
\end{aligned}
\]
since $h_{P_i}(\xi)+h_{P_i}(-\xi)$ is the width of $P_i$ and hence nonnegative. Integrating over
$S^{2m-1}$ and using $\int\mu(-\xi)d\sigma=\int\mu(\xi)d\sigma$ gives
$\frac{1}{\omega_{2m}}\int\sum_{\ell=1}^{n}\ell\,g_\ell\,d\sigma\le\frac{n+1}{\omega_{2m}}\int\mu\,d\sigma$, and
therefore, by \eqref{eq:expnewpointwise},
\[
\sum_jm_f(r,D_j)=\frac{r}{\omega_{2m}}\int_{S^{2m-1}}\sum_ju_j(\xi)\,d\sigma+O(1)\ \le\ (n+1)\,T_f(r)+O(1),
\]
that is \eqref{eq:expgriffiths} and its proximity form.
\end{proof}

\smallskip
\noindent\emph{The case $m=1$: the two-end form.} For $m=1$ let $a=(a_i)$, $b=(b_i)$, $A=\max_ia_i$, $B=\min_ib_i$; by \eqref{eq:expdefect1}
$\deff_f(D_j)=(u_j+v_j)/(d(A-B))$ with $u_j=dA-h_{S(Q_j)}(a)$ and $v_j=m_{S(Q_j)}(b)-dB$. The estimate above
gives, at the index $\kappa$ where $a$ is maximal and at the index $\kappa'$ where $b$ is minimal,
\begin{align}
u_j&\ \le\ A-\max_{i\in\Th_\kappa(Q_j)}a_i &&\text{when }E_\kappa\in D_j,
\label{eq:expstep1}\\
v_j&\ \le\ \min_{i\in\Th_{\kappa'}(Q_j)}b_i-B &&\text{when }E_{\kappa'}\in D_j.
\label{eq:expstep2}
\end{align}
with $u_j\le0$, respectively $v_j\le0$, when the corresponding coordinate point is not on $D_j$.
Since $a_i\ge B$ and $b_i\le A$, this gives
$u_j,v_j\le A-B$, hence $\deff_f(D_j)\le2/d$: the bound for a single hypersurface, which is the
classical form of Theorem \ref{thm:single}.

\begin{remark}\label{rem:twoorders}
For $m=1$ the two ends play different roles: $u_j$ is measured at the index where $a$ is maximal and
$v_j$ at the index where $b$ is minimal, and the two orderings are independent. That is what the
two-end form of the defect displays, and it is the reason why the examples of \S\ref{ss:fail} and
\S\ref{ss:attained} are computed from $u$ and $v$ separately. For the sum neither ordering is needed: one count at
$\kappa(\xi)$, carried out for each $\xi$, and the identity of Lemma \ref{lem:gap} suffice, which is
why Theorem \ref{thm:expmain} needs no hypothesis on the polytopes.
\end{remark}

\begin{theorem}[Second main theorem in proximity form]\label{thm:expsmt}
Under the hypotheses of Theorem \ref{thm:expmain} one has, for every $r$,
\begin{equation}\label{eq:expsmt}
\sum_{j=1}^{q}m_f(r,D_j)\ \le\ (n+1)\,T_f(r)+O(1) .
\end{equation}
Moreover, for $m=1$, a curve $f$ of exponential-sum type nondegenerate in its exponents, and a single
hypersurface $D$ of degree $d$ whose form has no cancellation against $f$ and which is smooth at
each coordinate point it contains, one has $m_f(r,D)\le2\,T_f(r)+O(1)$.
\end{theorem}

\begin{proof}
The first assertion is \eqref{eq:expsmt}, which is \eqref{eq:expgriffiths} in proximity form; it was
proved above by integrating the pointwise estimate, the error being $O(1)$ by
Remark \ref{rem:expO1}. The passage between the two forms uses only the first
main theorem: $m_f(r,D_j)=d\,T_f(r)-N_f(r,D_j)+O(1)$ together with
$m_f(r,D_j)=\frac{r}{\omega_{2m}}\int_{S^{2m-1}}u_j(\xi)\,d\sigma+O(1)$ gives
$N_f(r,D_j)=\frac{r}{\omega_{2m}}\int_{S^{2m-1}}h_{S(Q_j)}(\sigma)\,d\sigma+O(1)$, whence
$m_f(r,D_j)=d\,T_f(r)\,\deff_f(D_j)+O(1)$. For the second assertion, by \eqref{eq:expdefect1}
$\deff_f(D)=(u+v)/(d(A-B))$ with $u=dA-h_S(a)$ and $v=m_S(b)-dB$, and the pointwise bounds
\eqref{eq:expstep1} and \eqref{eq:expstep2} give $u\le A-B$ and $v\le A-B$, since $a_i\ge B$ and
$b_i\le A$; hence $\deff_f(D)\le2/d$ and
$m_f(r,D)=d\,T_f(r)\,\deff_f(D)+O(1)\le2\,T_f(r)+O(1)$.

The first main theorem alone gives $m_f(r,D)\le d\,T_f(r)+O(1)$, the degree entering on the right.
The bound above divides that constant by $d/2$, and is therefore an improvement exactly for $d\ge3$;
for $d\le2$ it is implied by the first main theorem, since $d\,T_f\le2\,T_f$. The estimate itself is
uniform in $d$: the inequalities $u\le A-B$ and $v\le A-B$ hold in either range, and $\deff_f\le2/d$ is
then weaker than $\deff_f\le1$ for $d\le2$. Hence the assertion is stated for every $d$, as is its
tropical analogue (Theorem \ref{thm:single}), its content being concentrated in the range $d\ge3$.
\end{proof}

\begin{remark}\label{rem:expsmt}
As in the tropical category (Remark \ref{rem:twoforms}), the error in \eqref{eq:expsmt} is $O(1)$ and
there is no ramification term: the first main theorem is exact up to $O(1)$, and $N_f$ is computed
exactly by the slope of the Newton polytope, so the constant $n+1$ comes entirely from the Hall
condition of Lemma \ref{lem:clhall}. The second assertion corresponds to the tropical bound
$\deff\le2/d$ for one hypersurface (Theorem \ref{thm:single}); in both categories it uses smoothness at
two coordinate points only, and no normal crossing condition, and in both it improves on the trivial
bound only for $d\ge3$.
\end{remark}

\subsection{Examples and the hypothesis on the exponents}\label{ss:expexamples}

\begin{example}\label{ex:expn1}
Take $n=1$, $d=3$, $f=[1:e^z+2e^{\sqrt2\,z}]$ and $Q=x_0^2x_1+x_0x_1^2$. Then $a=(0,\sqrt2)$,
$b=(0,1)$, $A-B=\sqrt2$, $S=\{(2,1),(1,2)\}$, so $h_S(a)=2\sqrt2$, $m_S(b)=1$ and by
\eqref{eq:expdefect1}
\[
\deff_f(D)=1-\frac{2\sqrt2-1}{3\sqrt2}=\frac13+\frac{1}{3\sqrt2}=0.5690\ldots<\frac23 .
\]
The exponents are not rational, which is why Definition \ref{def:qind} asks for linear independence
over $\QQ$ rather than integrality.
\end{example}

\begin{example}\label{ex:expeq}
Let $f=[1:e^z]$ and $D=\{x_0x_1=0\}$, of degree $2$. Then $Q\circ\mathbf f=e^z$ has the single exponent
$1$, so $N_f(r,D)=0$ and $\deff_f(D)=1=2/2$: the bound of Theorem \ref{thm:expmain} is attained. The
divisor is not smooth, but it is smooth at each of the two coordinate points it contains, which is
what the theorem requires.
\end{example}

\begin{example}\label{ex:expcancel}
The following example shows that the two arithmetic hypotheses of Theorem \ref{thm:expmain} ---
nondegeneracy of the exponents and absence of cancellation --- cannot be dropped together: here the
exponents fail to be $\QQ$-linearly independent and coefficients in two exponent classes cancel.
Let $f=[1:e^z:e^{3z}]$ and let $Q$ be the smooth quartic form
\[
Q=x_0^3x_2-x_0x_1^3+x_0^2x_1x_2-x_1^4+x_0x_2^3,
\]
of degree $4$. Then
$Q\circ\mathbf f=(e^{3z}-e^{3z})+(e^{4z}-e^{4z})+e^{9z}=e^{9z}$, so $f$ omits
$D=\{Q=0\}$ and $\deff_f(D)=1$, although $(n+1)/d=3/4$. Here $a=(0,1,3)$ satisfies $3a_1=2a_0+a_2$ and
$f(\CC)$ lies in the cubic $x_1^3=x_0^2x_2$; the curve is algebraically degenerate, and the
coefficients in the exponent classes $3$ and $4$ cancel, so that \eqref{eq:expdefect1} no longer
holds. Here $\New(Q)=[3,9]$, $P=[0,3]$ and
$d=4$, so using $\New(Q)$ in \eqref{eq:expdefect} would give
$\deff_f(D)=1-w([3,9])/(4w([0,3]))=1/2$, whereas $\New_{\mathbf f}(Q)=\{9\}$ and the actual defect
is $\deff_f(D)=1$; this is precisely the cancellation absorbed by $\New_{\mathbf f}(Q)$. Note that
$Q$ is smooth, that the only coordinate points on $D$ are $E_0$ and $E_2$, and that a single divisor
is trivially of normal crossings: it is the arithmetic hypotheses on the exponents which fail.
\end{example}

\subsection{The jet conditions of Hu and Yang}\label{ss:hy}

The class treated in \cite{HuYang11} is cut out by conditions on the jets of the curve. Their
Theorem 1.1 assumes: (i) $D_1+\cdots+D_q$ of simple normal crossings; (ii) $f(\CC)\not\subset\supp(D)$
and $f_k(\CC)\not\subset\supp(D_j)$ for $1\le k\le n-1$, $f_k$ being the $k$-th jet curve of $f$;
(iii) the existence of homomorphisms $t_k\colon f_k(T(\PP^n))\to f_k(T(\PP^n))$ such that
$\tilde f_1\wedge t_1(\tilde f_1)\wedge\cdots\wedge\tilde f_{n-1}\wedge t_{n-1}(\tilde f_{n-1})\not\equiv0$,
the $\tilde f_k$ being the lifted jet sections; and (iv) the admissibility $Y_{t_k}(r)\le\varepsilon T_f(r)$.
Under (i)--(iv) they prove
$(qd-n-1)T_f(r)\le\sum_jN_f(r,D_j)-N_W(r,0)+\sum_kY_{t_k}(r)+O(\log^+T_f(r))+O(\varepsilon\log r)$,
whence $\sum_j\deff_f(D_j)\le(n+1)/d$.

The two sets of hypotheses are not comparable. Conditions (ii)--(iv) are conditions on the jets, which
Theorem \ref{thm:expmain} does not impose; our geometric hypothesis is weaker, being local at the
coordinate points; and the arithmetic hypothesis of Definition \ref{def:qind} is not implied by
theirs. For a curve with single-term components the jets are given explicitly, $f_i^{(k)}=\lambda_i^kf_i$,
so that $f_k=f$ projectively and the wedge in (iii) becomes a Wronskian of exponentials, which does not
vanish; this is presumably how \cite{HuYang11} reaches Biancofiore's class. For $d=1$, i.e.\ for
hyperplanes, the defect relation for exponential curves is Toda's theorem \cite{Toda01}. For sums,
$f_i^{(k)}=\sum_j\lambda_{ij}^kc_{ij}e^{\lambda_{ij}z}$ is a new exponential sum for every $k\ge1$, so
that the jet curve is a new object and the existence of $t_k$ is not clear. In the range where both
results apply --- exponential curves, normal crossings, $q>(n+1)/d$ --- Theorem \ref{thm:expmain} is
the stronger statement: it gives the defect of each $D_j$ and no $\varepsilon$.

\subsection{Complex exponents}\label{ss:expcomplex}

The class of Definition \ref{def:expclass} is tied to the real structure of $\CC^m$: as noted above,
it is not preserved by a general complex-linear change of variables. This restriction is
unnecessary. Write $\langle\lambda,z\rangle=\sum_k\lambda_kz_k$ and define the $\RR$-linear map
\begin{equation}\label{eq:Phi}
\Phi\colon\CC^m\simeq\RR^{2m}\longrightarrow\RR^{2m},\qquad
\Phi(z)=(\operatorname{Re}z,-\operatorname{Im}z),\qquad
\widetilde\lambda=(\operatorname{Re}\lambda,\operatorname{Im}\lambda)\in\RR^{2m}.
\end{equation}
Then $\Phi$ is an isometry, $\|\Phi(z)\|=\|z\|$, with
$\langle\Phi(z),\Phi(w)\rangle=\operatorname{Re}\sum_kz_k\overline{w_k}$, hence
$\Phi(e^{i\varphi}z)=\cos\varphi\,\Phi(z)+\sin\varphi\,\Phi(iz)$ and $\Phi(iz)\perp\Phi(z)$; moreover
\begin{equation}\label{eq:complexisometry}
\operatorname{Re}\langle\lambda,z\rangle=\langle\widetilde\lambda,\Phi(z)\rangle
\qquad(\lambda,z\in\CC^m).
\end{equation}
Thus $|e^{\langle\lambda,r\theta\rangle}|=e^{r\langle\widetilde\lambda,\Phi(\theta)\rangle}$, and
$\theta\mapsto\Phi(\theta)$ is a measure-preserving bijection of $S^{2m-1}$ taking great spheres to
great spheres.

\begin{definition}\label{def:complexexp}
A holomorphic map $f\colon\CC^m\to\PP^n(\CC)$ is of \emph{complex exponential-sum type} if it has a
reduced representation
\[
f_i(z)=\sum_{j=1}^{k_i}c_{ij}e^{\langle\lambda_{ij},z\rangle},\qquad
\lambda_{ij}\in\CC^m,\quad c_{ij}\in\CC^*,
\]
with the $\lambda_{ij}$ pairwise distinct for each $i$. Put
$\widetilde\lambda_{ij}=(\operatorname{Re}\lambda_{ij},\operatorname{Im}\lambda_{ij})$,
$\widetilde P_i=\operatorname{conv}\{\widetilde\lambda_{ij}\}\subset\RR^{2m}$,
$\widetilde P=\operatorname{conv}(\widetilde P_0\cup\cdots\cup\widetilde P_n)$, and
\[
\sigma_i(\xi)=h_{\widetilde P_i}(\xi),\qquad \mu(\xi)=\max_i\sigma_i(\xi)\qquad(\xi\in\RR^{2m}).
\]
The map is \emph{nondegenerate in its complex exponents} if the nonzero vectors
$\widetilde\lambda_{ij}$ are linearly independent over $\QQ$ in $\RR^{2m}$. For a form $Q$ of
degree $d$ write
\[
\widetilde{\New}_{\mathbf f}(Q):=\operatorname{conv}\{\widetilde\lambda:\
\widetilde\lambda\ \text{is an exponent of }Q\circ\mathbf f\text{ with nonzero coefficient}\},
\]
\[
\widetilde{\mathcal P}(Q):=\operatorname{conv}\Bigl\{\sum_i\sum_{\nu=1}^{I_i}\widetilde\lambda_{ij_{i\nu}}:\
I\in S(Q),\ 1\le j_{i\nu}\le k_i\Bigr\},
\]
where the exponents of $Q\circ\mathbf f$ are read in $\RR^{2m}$ via $\widetilde\lambda$; we say that
\emph{$Q$ has no cancellation against $\mathbf f$} when
$\widetilde\New_{\mathbf f}(Q)=\widetilde{\mathcal P}(Q)$. Also define
$w(\widetilde P)=\frac1{\omega_{2m}}\int_{S^{2m-1}}h_{\widetilde P}(\xi)\,d\sigma(\xi)$ for convex
bodies $\widetilde P\subset\RR^{2m}$. When all $\lambda_{ij}$ are real,
$\widetilde P_i=P_i\times\{0\}$ and $w(\widetilde P)=w(P)$ by \eqref{eq:meanwidth2} and the
isometry $\Phi$.
\end{definition}

\begin{lemma}\label{lem:complexslopes}
Let $f$ be of complex exponential-sum type and let $Q$ be of degree $d$ with
$Q\circ\mathbf f\not\equiv0$. Then for almost every $\theta\in S^{2m-1}$ there is
$r_0(\theta)\ge0$ such that
\[
\log|f_i(r\theta)|=r\,\sigma_i(\Phi(\theta))+O(1),\qquad
\log|Q\circ\mathbf f(r\theta)|=r\,h_{\widetilde\New_{\mathbf f}(Q)}(\Phi(\theta))+O(1)
\]
for all $r\ge r_0(\theta)$, and
\begin{equation}\label{eq:complexslopesO1}
\begin{aligned}
T_f(r)&=\frac{r}{\omega_{2m}}\int_{S^{2m-1}}\mu\,d\sigma+O(1),\\
N_f(r,D)&=\frac{r}{\omega_{2m}}\int_{S^{2m-1}}h_{\widetilde\New_{\mathbf f}(Q)}\,d\sigma+O(1),
\qquad
m_f(r,D)=\frac{r}{\omega_{2m}}\int_{S^{2m-1}}u_Q\,d\sigma+O(1),
\end{aligned}
\end{equation}
with $u_Q(\xi)=d\mu(\xi)-h_{\widetilde\New_{\mathbf f}(Q)}(\xi)$. If in addition all
$\lambda_{ij}$ are nonzero and the vectors $\widetilde\lambda_{ij}$ are $\QQ$-linearly independent,
then $\widetilde\New_{\mathbf f}(Q)=\widetilde{\mathcal P}(Q)$, so $Q$ has no cancellation against
$\mathbf f$,
$h_{\widetilde\New_{\mathbf f}(Q)}(\xi)=\max_{I\in S(Q)}\sum_iI_i h_{\widetilde P_i}(\xi)
=h_{S(Q)}(\sigma(\xi))$ for every $\xi$, and $u_Q=d\mu-h_{S(Q)}(\sigma)$.
\end{lemma}

\begin{proof}
By \eqref{eq:complexisometry}, for $z=r\theta$ the logarithms of $|f_i(z)|$ and
$|Q\circ\mathbf f(z)|$ are those of exponential sums with \emph{real} exponents
$\widetilde\lambda$ evaluated at $\xi=\Phi(\theta)\in S^{2m-1}$. Since $\Phi$ is an isometry, the
argument of Lemma \ref{lem:expslopes} applies verbatim with $\RR^{2m}$ in place of $\RR^m$: off the
finitely many great spheres on which two exponents of a component $f_i$ or of $Q\circ\mathbf f$ have
equal value $\langle\widetilde\lambda,\xi\rangle$, a unique term dominates and the error is $O(1)$
uniformly for $r\ge r_0(\theta)$.

For the $O(1)$ form of the integrated estimates, repeat the slicing argument of
Remark \ref{rem:expO1}. On the complex line $w\mapsto w\theta$ the function
$g_\theta(w)=Q\circ\mathbf f(w\theta)=\sum_\nu c_\nu e^{\alpha_\nu(\theta)w}$ is a one-variable
exponential sum with complex exponents $\alpha_\nu(\theta)=\langle\lambda_\nu,\theta\rangle$, and
\[
\operatorname{Re}\bigl(e^{i\varphi}\alpha_\nu(\theta)\bigr)
=\langle\widetilde\lambda_\nu,\Phi(e^{i\varphi}\theta)\rangle
=\cos\varphi\,\langle\widetilde\lambda_\nu,\Phi(\theta)\rangle
+\sin\varphi\,\langle\widetilde\lambda_\nu,\Phi(i\theta)\rangle .
\]
Hence Langer's theorem \cite{Langer31}, applied to $g_\theta$ and averaged over the Hopf fibres of
$d\sigma$, gives the second formula of \eqref{eq:complexslopesO1} with an $O(1)$ error uniform in
$r$; applying it to the components $f_i$ gives the first, and the third follows from the first main
theorem.

For the last assertion, let $\xi$ lie in the interior of a cone of the common refinement of the
normal fans of the $\widetilde P_i$, avoiding the finitely many hyperplanes on which two of the
functions $\sum_iI_ih_{\widetilde P_i}(\xi)$, $I\in S(Q)$, agree or two
$\langle\widetilde\lambda_{ij},\xi\rangle$ with fixed $i$ agree. If
$I,I'\in S(Q)$ with $\sum_iI_i=\sum_iI'_i=d$ gave the same function, then on an open cone where
each $h_{\widetilde P_i}(\xi)=\langle\widetilde\lambda_{ij_i},\xi\rangle$ is attained at a single
$j_i$ one would have $\sum_i(I_i-I'_i)\widetilde\lambda_{ij_i}=0$, forcing $I=I'$ by the
$\QQ$-linear independence of the $\widetilde\lambda_{ij}$. Thus the maximal
$\sum_iI_ih_{\widetilde P_i}(\xi)$ is attained at a unique $I^*$, and its exponent
$\sum_iI_i^*\widetilde\lambda_{ij_i^*}$ comes from a single monomial of $Q$ and a single dominant
term of each $f_i$; its coefficient is nonzero, so no cancellation removes it. By continuity of support functions this
holds for every $\xi$, giving $h_{\widetilde\New_{\mathbf f}(Q)}=h_{S(Q)}(\sigma)=h_{\widetilde{\mathcal P}(Q)}$;
since $\widetilde\New_{\mathbf f}(Q)\subseteq\widetilde{\mathcal P}(Q)$ as well, the two convex
bodies coincide, which is the asserted absence of cancellation. Zero exponents are not covered: a constant
term can still make two monomials of $Q$ share an exponent, which is why
Theorem \ref{thm:complexexpmain} assumes cancellation away explicitly.
\end{proof}

\begin{theorem}[Griffiths bound for complex exponential sums]\label{thm:complexexpmain}
Let $f\colon\CC^m\to\PP^n(\CC)$ be of complex exponential-sum type, nondegenerate in its complex
exponents, with $w(\widetilde P)>0$. Let $D_1,\dots,D_q$ be hypersurfaces of a common degree $d$
such that, for every $j$, $f(\CC^m)\not\subset D_j$ and $Q_j$ has no cancellation against
$\mathbf f$; each $D_j$ is smooth at every coordinate point $E_k$ it contains, and
$D_1+\cdots+D_q$ has normal crossings there. Then
\[
\deff_f(D_j)=1-\frac{w(\widetilde\New_{\mathbf f}(Q_j))}{d\,w(\widetilde P)}
=\frac{\int_{S^{2m-1}}u_{Q_j}\,d\sigma}{d\int_{S^{2m-1}}\mu\,d\sigma},
\]
and
\[
\sum_{j=1}^{q}\deff_f(D_j)\ \le\ \frac{n+1}{d},
\qquad\text{equivalently}\qquad
\sum_{j=1}^{q}m_f(r,D_j)\ \le\ (n+1)\,T_f(r)+O(1)\quad\text{for every }r .
\]
\end{theorem}

\begin{proof}
By Lemma \ref{lem:complexslopes} we may work with $\xi\in S^{2m-1}$ and
$\sigma(\xi)=(h_{\widetilde P_0}(\xi),\dots,h_{\widetilde P_n}(\xi))$, and put
$u_j(\xi)=d\mu(\xi)-h_{S(Q_j)}(\sigma(\xi))$; by hypothesis every $Q_j$ has no cancellation against
$\mathbf f$, so $u_{Q_j}=u_j$.
The four steps of the proof of Theorem \ref{thm:expmain} now apply verbatim with $\xi$ in place of
$\operatorname{Re}\theta$. Fix $\xi$ and let $\kappa$ be an index at which $\sigma(\xi)$ is maximal.
If $E_\kappa\notin D_j$ then $d\,e_\kappa\in S(Q_j)$, so $u_j\le0$; if $E_\kappa\in D_j$, smoothness
at $E_\kappa$ gives $e_i+(d-1)e_\kappa\in S(Q_j)$ for every $i\in\Th_\kappa(Q_j)$, whence
$u_j\le\mu-\sigma_i$, and the rank count with normal crossings through Lemma \ref{lem:clhall} and
Lemma \ref{lem:hallk} yields
$\sum_ju_j(\xi)\le\sum_{\ell=1}^n\ell\,g_\ell(\sigma(\xi))$.
By Lemma \ref{lem:gap} applied to $\sigma(\xi)$ and to $\sigma(-\xi)$,
\[
\begin{aligned}
&\sum_{\ell=1}^n\ell\,g_\ell(\sigma(\xi))+\sum_{\ell=1}^n\ell\,g_\ell(\sigma(-\xi))\\
&\qquad=(n+1)\bigl(\mu(\xi)+\mu(-\xi)\bigr)
-\sum_i\bigl(h_{\widetilde P_i}(\xi)+h_{\widetilde P_i}(-\xi)\bigr)
\le(n+1)\bigl(\mu(\xi)+\mu(-\xi)\bigr),
\end{aligned}
\]
the subtracted terms being the widths of the $\widetilde P_i$. Integrating over $S^{2m-1}$ and
using $\int\mu(-\xi)\,d\sigma=\int\mu(\xi)\,d\sigma$ gives
$\sum_jm_f(r,D_j)\le(n+1)T_f(r)+O(1)$, hence the defect bound.
\end{proof}

\begin{remark}\label{rem:complexinvariance}
Theorem \ref{thm:complexexpmain} strictly contains Theorem \ref{thm:expmain}: for real exponents
$\widetilde\lambda_{ij}=(\lambda_{ij},0)$ and the two notions of nondegeneracy coincide. Both
statements carry the same cancellation hypothesis: nondegeneracy alone does not exclude
cancellation, since a constant term in a component can make two monomials of $Q$ share an exponent;
by Lemma \ref{lem:complexslopes} the hypothesis is automatic once all $\lambda_{ij}$ are nonzero and
their vectors $\widetilde\lambda_{ij}$ are $\QQ$-linearly independent. For
$m=1$, two exponents $\lambda=\sqrt p+i\sqrt q$, $\lambda'=\sqrt{p'}+i\sqrt{q'}$ with distinct
primes give $\widetilde\lambda=(\sqrt p,\sqrt q)$ and
$\widetilde\lambda'=(\sqrt{p'},\sqrt{q'})$, which are $\QQ$-linearly independent in $\RR^2$ since
$\sqrt{pq'}-\sqrt{p'q}\ne0$; such a curve has no presentation with real exponents. Nor does
$\QQ$-linear independence bound the number of exponents from above: in $\RR^{2m}$ the vectors
$(\sqrt p,0,\dots,0)$ with $p$ running through distinct primes are $\QQ$-linearly independent in any
finite number, so the arithmetic hypothesis constrains rational relations among the exponents rather
than their cardinality. Moreover the complex class is stable under arbitrary invertible complex-linear
changes $z\mapsto Az+b$ of the source. Writing $A=A_r+iA_i$ with $A_r,A_i\in M_m(\RR)$ and
$B_A=\begin{pmatrix}A_r&A_i\\-A_i&A_r\end{pmatrix}$, one has $\det B_A=|\det A|^2$,
$\Phi(Az+b)=B_A\Phi(z)+\Phi(b)$ and $\widetilde{A^T\lambda}=B_A^{\,T}\widetilde\lambda$; since
$B_A^{\,T}$ is invertible, nondegeneracy, the condition $w(\widetilde P)>0$ and the absence of
cancellation against $\mathbf f$ are all preserved under $A$, and the conclusion of
Theorem \ref{thm:complexexpmain} is invariant, removing the
restriction noted after Definition \ref{def:expclass}. The
two-end closed forms of \S\ref{ss:expdefect}--\S\ref{ss:expexamples} are specific to real
exponents, since for $\lambda_{ij}\in\CC^m$ the indicator $\sigma_i(\xi)$ is the support function
of a convex body in $\RR^{2m}$ rather than a pair of slopes; the general certificate above does
not use those closed forms.
\end{remark}

\section{Where the constant comes from}\label{sec:classical}

The constants of Theorems \ref{thm:anyk}, \ref{thm:expmain} and \ref{thm:complexexpmain} are the ratio
$c_1(K_{\PP^n}^{\vee})/c_1(\mathcal O_{\PP^n}(d))$ of \eqref{eq:classical}, and their proofs produce it
without curvature: $n+1$ is the number of coordinate directions, $d$ is the degree, and the content is
the allocation of the first among the second. In the classical category the same number appears twice:
as the dimension count for hyperplanes in general position, which is Cartan's argument for
$\sum\deff\le n+1$ \cite{Cartan}, and as the ratio $c_1(K_V^\vee)/c_1(L)$ of Chern classes, which
Carlson and Griffiths obtain from a volume form $\Psi$ on $V-(D_1+\cdots+D_q)$ with
$\operatorname{Ric}\Psi>0$ and $(\operatorname{Ric}\Psi)^n\ge\Psi$ \cite{CG}. Theorem \ref{thm:nc} is
literally the first of the two, with the orthant $\RR^{\{i\notin S\}}_{\ge0}$ in place of the
coordinate subspace. What Theorems \ref{thm:anyk} and \ref{thm:expmain} add is that the count alone
suffices, and that the degree enters only through $|I|=d$, once the defect is known exactly.

Two features distinguish these statements. First, the second main theorem
is exact up to $o(r)$ and carries no ramification term (Remark \ref{rem:twoforms} and
Theorem \ref{thm:expdefect}): in the tropical category the Jensen formula computes $N_f$ exactly, and
in the class of \S\ref{sec:exp} the counting function is asymptotically linear with a slope read off
from a Newton polytope, so that the classical function of the second main theorem --- a lower bound for
$N_f$ in the form of a truncated counting function \cite{NWY02} --- is not needed, and the constant
comes from capacity instead of from $N_W$. Second,
$\deff\le2/d$ for a single hypersurface and the two bounds of Theorem \ref{thm:twobounds} use only the
coordinate points of $\TP^n$ and the fact that the defect sees only asymptotic slopes.

What both categories bring out is that the hypothesis needed for the factor $1/d$ is combinatorial:
capacity, a Hall condition on the tangent data at the coordinate points, implies the bound, and normal
crossing implies capacity but not conversely (\S\ref{ss:sharpnc}, \S\ref{ss:proviso}). The factor
$1/d$ therefore comes from a Hall matching of tangent data and not from smoothness; this is the
content of Theorem \ref{thm:nc} and of Lemma \ref{lem:clhall}.

For curves the comparison is sharper. The case $m=1$ of Theorem \ref{thm:expmain} needs no
condition on the image of $f$ --- only the condition on its exponents (Remark \ref{rem:qind}) ---
whereas the results available for curves \cite{Biancofiore82,Biancofiore83,Han15,HuYang11} impose, in
each case, a restriction which makes the ramification term of the second main theorem disappear. In
both of our proofs the data which replace that term are the two characteristic vectors: in the
tropical category the slopes $\sigma(1)=a$ and $\sigma(-1)=-b$ at the two ends of $\RR$, in the
classical category the vectors $a(\xi)$ and $b(\xi)$ of \S\ref{sec:exp}.

We conclude by returning to the table of \S\ref{ss:dictionary}. There the correspondence
was internal and analytic, tropical against exponential sums; here it is external, classical against
arithmetic. By Vojta's dictionary \cite{Vojta87}, Cartan's second main theorem for hyperplanes in
general position --- the case $d=1$ of the classical column --- corresponds to Schmidt's subspace
theorem; the Shiffman conjecture \cite{Shiffman79}, proved by Ru \cite{Ru04}, to the subspace theorem
for hypersurfaces obtained in the same year by Corvaja and Zannier \cite{CZ04}; and the
Carlson--Griffiths relation \eqref{eq:classical} to Vojta's main conjecture, the ramification term
corresponding to the logarithmic discriminant of the point. Read together with the table, this says
that what the tropical column computes --- a Hall matching of tangent data, hence a constant attached
to supports alone --- is the combinatorial counterpart of what the arithmetic column measures by its
discriminant.

From this point of view Theorems \ref{thm:anyk} and \ref{thm:expmain} show that the constant $(n+1)/d$ can be produced by
such a matching alone, with no curvature and no ramification, once the defect is exact. The
combinatorial mechanism here --- normal crossings replaced by a
matching of tangent data --- is of the same kind as the filtration method of Faltings and W\"ustholz \cite{FW94}
underlying the Nevanlinna constant of Ru and Vojta \cite{RuVojta20} and the arithmetic results of
Evertse and Ferretti \cite{EvertseFerretti08}. What is new in the present two categories is that,
where the computation is exact, the Hall condition not only suffices but already yields the precise
constant. The tropical and the exponential-sum categories have neither a discriminant term nor an
exceptional set: the second main theorem holds for every curve with an $O(1)$ error. The proofs
above therefore isolate the purely combinatorial part of the constant: once the defect is exact,
$(n+1)/d$ is a matching number attached to the supports alone, realized by the tropical theorem and,
through the same certificate, by its classical counterpart.

\section*{Acknowledgements}

The author is supported by the National Natural Science Foundation of China (\#12571082).

\end{document}